\documentclass[11pt,a4paper]{article}
\usepackage[T1]{fontenc}
\usepackage{lmodern}
\usepackage{amsmath,amssymb,amsthm,mathtools}
\usepackage{mathrsfs}
\usepackage[textwidth=150mm,textheight=230mm,centering]{geometry}
\usepackage{cite}
\usepackage[hidelinks]{hyperref}
\usepackage{microtype}
\allowdisplaybreaks[2]
\numberwithin{equation}{section}

\newtheorem{theorem}{Theorem}[section]
\newtheorem{proposition}[theorem]{Proposition}
\newtheorem{lemma}[theorem]{Lemma}
\newtheorem{corollary}[theorem]{Corollary}
\theoremstyle{definition}

\newtheorem{example}[theorem]{Example}
\newtheorem{remark}[theorem]{Remark}

\newcommand{\R}{\mathbb R}
\newcommand{\C}{\mathbb C}
\newcommand{\Ric}{\operatorname{Ric}}
\newcommand{\tr}{\operatorname{tr}}
\newcommand{\divg}{\operatorname{div}}
\newcommand{\Hess}{\operatorname{Hess}}
\newcommand{\ip}[2]{\langle #1,#2\rangle}
\newcommand{\eps}{\varepsilon}
\newcommand{\keywords}[1]{\par\smallskip\noindent\textbf{Keywords}\quad #1}
\newcommand{\msc}[1]{\par\smallskip\noindent\textbf{Mathematics Subject Classification (2020)}\quad #1}

\newcommand{\Sec}{\operatorname{Sec}}
\newcommand{\dist}{\operatorname{dist}}
\newcommand{\Span}{\operatorname{span}}
\newcommand{\Avg}{\operatorname{Avg}}
\newcommand{\D}{\mathcal D}
\newcommand{\K}{\mathcal K}
\newcommand{\V}{\mathcal V}
\newcommand{\sph}{\mathbb S^3}
\newcommand{\one}{\mathbf 1}
\newcommand{\drm}{d_{\mathrm{rem}}}
\newcommand{\op}{\mathrm{op}}
\newcommand{\dvol}{\,d\mu}
\newcommand{\RR}{\mathcal R}
\newcommand{\PT}{\mathcal P}
\newcommand{\abs}[1]{\lvert #1\rvert}

\title{Sublinear Liouville Theorems for Magnetic Maps and the Geometry of the Source Vector Field}
\author{Xin Huang \and Hui Liu}
\hypersetup{pdfauthor={Xin Huang},pdftitle={Sublinear Liouville Theorems for Magnetic Maps and the Geometry of the Source Vector Field}}
\date{}

\begin{document}
\maketitle

\begin{abstract}
We study sublinear rigidity of magnetic maps into Hadamard manifolds and its dependence on the direction of the source field. A Cheng estimate gives an exact radial integrability criterion for uniform rigidity at small coupling on Euclidean space. Under a square potential bound and a curvature condition, the differential vanishes successively along bounded Killing fields. For a family of fields of the same pointwise length on a Euclidean product, a signed rotational integral classifies all sublinear solutions into the complex line. An arbitrarily small fixed tilt can produce nonconstant solutions. Equality at every radius in the spherical comparison determines a totally geodesic flat with a parallel complex structure when the magnetic coupling is nonzero. Uniformly negative target curvature or a smaller asymptotic cone angle on the source restores rigidity for every angle in the family.
\end{abstract}
\msc{58E20, 53C43, 35B53, 35B45}

\section{Introduction and Main Results}\label{sec:intro}

\subsection{The Magnetic Equation and Cheng's Liouville Problem}\label{sec:problem}

For magnetic maps on a Euclidean product, a change of direction of the source vector field can alter the Liouville property even when its length is fixed at every point. In the family considered here, an arbitrarily small fixed tilt away from translation produces nonconstant sublinear maps into the complex line. We examine how this dependence on direction changes with the geometry of the source and the curvature of the target.

Cheng \cite{Cheng} proved that a harmonic map of sublinear growth from a complete manifold of nonnegative Ricci curvature into a Hadamard manifold is constant. Linear functions on Euclidean space show that the growth assumption is optimal. Li and Wang \cite{LiWang} studied the relation between scalar Liouville properties and convex hulls of harmonic images. For maps with nonzero tension, composition with a convex function on the target introduces a term of indefinite sign.

For magnetic maps the tension depends on the differential in a prescribed direction. Inoguchi and Munteanu \cite{InoguchiMunteanu2014,InoguchiMunteanu} considered a divergence-free field $\xi$ on the source and a closed two-form $F$ on the target. With the strength included in $F$, the equation for a smooth map $f:(M,g)\to(N,h)$ is
\begin{equation}\label{eq:mag}
   \tau_g(f)=\Phi(df(\xi)),\qquad h(\Phi U,V)=F(U,V).
\end{equation}
Here $\tau_g(f)$ is the trace of the second covariant derivative. Chen, Jost and Qiu \cite{ChenJostQiu} study $VT$-harmonic maps with a drift $df(V)$ and a quadratic tensor term. Their magnetic equation on a surface involves $df(e_1)\wedge df(e_2)$, whereas in \eqref{eq:mag} a skew-adjoint operator acts on a single directional derivative.

A magnetic trajectory gives a simple obstruction to Cheng's conclusion. On the real line take $\xi=\partial_t$ and on $\C$ take $\Phi=qi$ with $q\ne0$. For every $\rho>0$, the map $t\mapsto\rho e^{iqt}$ solves \eqref{eq:mag} and has image in a circle of radius $\rho$. Both fields are parallel, and the same example extends to any Euclidean product with a line.

We ask which geometric conditions on $\xi$ and $F$ force every solution of \eqref{eq:mag} satisfying
\begin{equation}\label{eq:sub}
    A(R):=\sup_{B_R(o)}d_N(f,p)=o(R)\qquad(R\to\infty)
\end{equation}
to be constant. The condition is independent of the base points $o\in M$ and $p\in N$ by the triangle inequality and inclusions of balls. With $P=\sup_N\|\Phi\|_{\op}$, the bound $|\tau_g(f)|\le P|\xi||df|$ discards the direction of $\xi$. We first illustrate the information lost in this step.

\subsection{Equal-Length Fields and the Role of Direction}\label{sec:introexample}

Consider $\R^4_y\times\R_s$ and identify the first factor with $\C^2$ by $y=(z_1,z_2)$. At distance $r=|y|$ from the axis, simultaneous rotation in the two complex coordinates gives the Killing field $Y(y)=iy$ of length $r$. Choose a smooth nonnegative function $a_0$ vanishing near zero and equal to $\delta/(r\log r)$ for large $r$, with the cutoff fixed and $\delta>0$ small. For any smooth real function $\theta$ the field
\[
    \xi_\theta=a_0(r)\left(\cos\theta(r)\,\partial_s+
                      \sin\theta(r)\,\frac{Y}{r}\right)
\]
is divergence-free and has length $a_0(r)$. All these fields commute with translation in $s$.

For the complex line with $\Phi=i$, pure translation forces every sublinear solution to be constant. For every fixed angle $0<\theta_0\le\pi/2$, there are nonconstant solutions of growth
\[
                A(R)\asymp R(\log R)^{-\delta\sin\theta_0/4}.
\]
Thus arbitrarily small fixed tilts away from translation can change the Liouville property. If $\theta(r)=\log\log r$ for large $r$, rigidity holds again, although the absolute value of the rotational coefficient has divergent integral. Example~\ref{ex:angles} gives these conclusions and a choice of angle for which the signed integral is unbounded in both directions.

Now fix the field with a positive constant angle and replace the complex line by the hyperbolic plane of curvature $-1$. Equip both surfaces with their area forms. In each case $\Phi$ is parallel and has norm one. On the hyperbolic plane every sublinear solution is constant.

There is a second way to recover rigidity. Keep the complex line as target and replace the first source factor by the rotationally symmetric manifold $P_\varphi^4$ with metric $dr^2+\varphi(r)^2g_{\sph}$. Here $g_{\sph}$ is the unit round metric, $\varphi$ is smooth and concave, $\varphi=r$ near zero and $\varphi(r)/r\to\alpha\in(0,1]$. Replacing $Y/r$ by $Y/\varphi$ preserves the length of the field. For $\alpha<1$ the first nonconstant angular modes have growth order strictly greater than one. This excludes the preceding examples for every angle under the hypotheses below.

\subsection{Main Results and the Structure of the Proof}\label{sec:main}

Throughout the paper $M$ is connected, complete and noncompact, with $\Ric_M\ge0$, and $N$ is a finite-dimensional Hadamard manifold. Write $P_t=e^{t\Delta}$ for the heat semigroup on $M$. The two bounds used below involve the heat integrals of \eqref{eq:D} and \eqref{eq:K},
\[
 \D_R(d)=\sup_{x\in M}\int_0^{R^2}
      \big[P_t(d^2\one_{B_{2R}(o)})(x)\big]^{1/2}\frac{dt}{\sqrt t},
 \qquad
 \K(a)=\sup_{x\in M}\int_0^\infty P_t(a^2)(x)\,dt .
\]
In $\D_\infty$ of \eqref{eq:Dinf} the time interval is $(0,\infty)$ and the spatial cutoff is omitted.

The first estimate concerns the full differential. Related gradient estimates for Euclidean elliptic systems were obtained by Duzaar and Mingione \cite{DuzaarMingione} using potentials of local quadratic averages. Han and Wang \cite{HanWang} control the differential of Sobolev maps from finite-dimensional $\mathrm{RCD}$ spaces into $\mathrm{CAT}(0)$ spaces by the oscillation and a potential of energy gaps under harmonic replacement. For smooth maps with a force bounded by a multiple of the differential, we determine exactly which radial bounds on this coefficient imply rigidity uniformly over all directions at small coupling.

\begin{theorem}\label{thm:A}
There are constants $\eps_n>0$ and $C_n<\infty$ depending only on $n=\dim M$ with the following properties.

\smallskip
\noindent\textup{(i)} Let $f:B_{2R}(o)\to N$ be smooth and satisfy $|\tau_g(f)|\le d|df|$ almost everywhere for a nonnegative locally square integrable function $d$. If $\D_R(d)\le\eps_n$, then
\begin{equation}\label{eq:introA}
          \sup_{B_R(o)}|df|\le \frac{C_n}{R} A(2R).
\end{equation}
In particular, every entire map satisfying the tension bound, $\D_\infty(d)\le\eps_n$ and \eqref{eq:sub} is constant.

\smallskip
\noindent\textup{(ii)} Let $M=\R^n$, $n\ge3$, and let $g_0:[0,\infty)\to[0,\infty)$ be smooth and nonincreasing. There exists $\eps>0$ such that all sublinear magnetic maps are constant for every smooth divergence-free field $|\xi(x)|\le\eps g_0(|x|)$ and every Hadamard target with $P\le1$ if and only if
\[
                       \int_0^\infty g_0(r)\,dr<\infty .
\]
If this integral diverges, counterexamples exist for every $\eps>0$ with $N=\C$ and $\Phi=i$.
\end{theorem}

The necessity in part~\textup{(ii)} follows from rotational fields of arbitrarily small strength. For an individual field, a symmetry can eliminate a component whose contribution to $\D_\infty$ is infinite. The next theorem separates the estimate on a ball from the successive use of that estimate on the entire manifold.

\begin{theorem}\label{thm:B}
Let $\xi$ be smooth and divergence-free, and suppose $P<\infty$. Assume that for some $L\ge0$ and every orthonormal pair $u,v$ in $TN$,
\begin{equation}\label{eq:introfield}
 \abs{\ip{(\nabla^N_u\Phi)v}{u}}\le L\sqrt{-\Sec_N(u\wedge v)}.
\end{equation}
For a Killing field $X$ put $a_X^2=P^2|\xi|^2+L^2\dist_g(\xi,\R X)^2$.

\smallskip
\noindent\textup{(i)} If $[X,\xi]=0$ and $\K(a_X)<4$, then every solution of \eqref{eq:mag} on $B_{2R}(o)$ satisfies
\begin{equation}\label{eq:introB}
 \sup_{B_R(o)}|df(X)|\le C(n,\K(a_X))\|X\|_{L^\infty(B_{2R}(o))}\frac{A(2R)}R .
\end{equation}

\smallskip
\noindent\textup{(ii)} Let $X_1,\ldots,X_k$ be bounded Killing fields. Put $\V_0=0$ and $\V_j=\Span\{X_1,\ldots,X_j\}$ pointwise. If
\[
       [X_j,\xi]\in\V_{j-1}\quad(1\le j\le k),
            \qquad \K(a_{X_1})<4,
\]
then every entire sublinear solution satisfies $df(\V_k)=0$. It is constant if $\D_\infty(\drm)\le\eps_n$, where $\drm=P\dist_g(\xi,\V_k)$. When each $[X_j,\xi]=0$, it suffices that $\min_j\K(a_{X_j})<4$.

\smallskip
\noindent\textup{(iii)} If $\xi=bX$ with $X$ bounded and Killing and $Xb=0$, then \eqref{eq:introB} with $a_X=P|\xi|$ and sublinear rigidity hold under $\K(P|\xi|)<4$ without \eqref{eq:introfield}.
\end{theorem}

The fields $X_j$ may have nonzero mutual brackets and their span may have variable rank. The minimum in part~\textup{(ii)} is a global condition for entire sublinear maps. In Example~\ref{ex:variable} it lies below four while another direction has potential greater than four. Example~\ref{ex:stages} exhibits a nonzero remaining force to which Theorem~\ref{thm:A} applies even though $\D_\infty(P|\xi|)=\infty$.

For the family \eqref{eq:family} on $P_\varphi^4\times\R_s$ in \eqref{eq:warped}, let $Y(\omega)=i\omega$ on the unit sphere and set
\[
 \xi_\theta=a_0\cos\theta\,\partial_s+\frac{b}{\varphi}Y,\qquad
 b=a_0\sin\theta,\qquad I(R)=\int_0^R b(r)\,dr .
\]
For a map independent of $s$ write $w(r)^2=\min_{q\in N}\int_{\sph}d_N(q,f(r,\omega))^2\,d\sigma$ with $d\sigma$ the round probability measure. The regular profile $q_B$ in \eqref{eq:comparisonode} satisfies
\[
        (\varphi^3 q_B')'=\varphi(3-\varphi B)q_B,\qquad
                         q_B(r)=r\ \text{near }0 .
\]
Thus $q_0(r)\omega_j$ is harmonic for each real coordinate $\omega_j$ on $\sph$.

\begin{theorem}\label{thm:C}
On the product \eqref{eq:warped} with $0<\alpha\le1$, let $a_0$ be smooth, nonnegative and zero near the pole. Suppose $\sup_{r>0}ra_0(r)\le1$ and $S_0:=\int_0^\infty ra_0(r)^2\,dr<\infty$. Assume in addition that
\begin{equation}\label{eq:introprofile}
          S_0<8\alpha\qquad\text{or}\qquad
          \sup_{r>0}\varphi(r)a_0(r)\le2\alpha .
\end{equation}
The second alternative holds automatically if $\alpha\ge1/2$. For any smooth angle $\theta$ take $\xi_\theta$ as above. Assume \eqref{eq:introfield} and $P^2+L^2\le1$. Then every entire sublinear solution of \eqref{eq:mag} is independent of $s$.

\smallskip
\noindent\textup{(i)} If $\alpha=1$, $N=\C$ and $\Phi=i$, there exists a nonconstant sublinear solution if and only if $I(R)\to+\infty$ or $I(R)\to-\infty$. In the first case all sublinear solutions are
\[
           c+u_+(r)(c_1z_1+c_2z_2),\qquad
                  u_+(r)\sim C_+e^{-I(r)/4},
\]
and in the second case they are
\[
           c+u_-(r)(c_1\bar z_1+c_2\bar z_2),\qquad
                  u_-(r)\sim C_-e^{I(r)/4}.
\]
Here $c,c_1,c_2\in\C$ are arbitrary, $C_\pm>0$, and $u_\pm$ are the regular solutions of \eqref{eq:firstprofiles} normalized to be one near zero.

\smallskip
\noindent\textup{(ii)} If $\alpha=1$ and $N$ is any target as above, a nonconstant solution independent of $s$ has spherical standard deviation $w$ as in \eqref{eq:variance} satisfying, for all large $r$,
\begin{equation}\label{eq:introsharp}
                  w(r)\ge c_f r\exp\left(-\frac P4\int_0^r |b(\rho)|\,d\rho\right)
\end{equation}
with $c_f>0$. If $b$ has one sign, $\int_0^\infty|b|<\infty$ is equivalent to sublinear rigidity simultaneously for all targets and fields in the stated class. For arbitrary $b$ this integrability is sufficient.

\smallskip
\noindent\textup{(iii)} If $\Sec_N\le-\lambda^2$ for some $\lambda>0$, then every sublinear solution is constant for every $\theta$. In fact, every nonconstant solution independent of $s$ satisfies
\[
                  w(r)\ge c_f q_0(r)\ge c_f r
                  \qquad\text{for all sufficiently large }r .
\]

\smallskip
\noindent\textup{(iv)} If $0<\alpha<1$, every sublinear solution is constant for every $\theta$. Every nonconstant solution independent of $s$ satisfies
\[
           \liminf_{r\to\infty}\frac{\log w(r)}{\log r}
                \ge \sqrt{1+3/\alpha^2}-1 .
\]
The coefficient $1/4$ in \eqref{eq:introsharp} and the exponent in \textup{(iv)} are optimal uniformly over the indicated class.
\end{theorem}

The two ways of recovering rigidity have different effects on the radial profile. Negative target curvature gives the full harmonic lower bound even for the reduced equation with only $P<\infty$ and $P\varphi|b|\le1$ (Theorem~\ref{thm:negativeprofile}). A smaller cone angle increases the order of $q_0$. On such a source the signed classification persists for maps into $\C$ independent of $s$ if growth is measured relative to $q_0$ (Proposition~\ref{prop:relative}).

There is also an exact equality statement. The quotient $w/q_{P|b|}$ is nondecreasing. If it is a positive constant on the entire interval $(0,\infty)$, the image lies in a totally geodesic Euclidean flat. When $P>0$ and $b\not\equiv0$, the smallest such flat has real dimension two or four, $\Phi/P$ induces a parallel orthogonal complex structure on it, and the angular map is complex linear or conjugate linear according to the sign of $b$. Corollary~\ref{cor:magneticflat} also gives the converse. Agreement of growth orders alone would give no such equality in the comparison argument.

The paper is organized as follows. In \S\ref{sec:bochner} we derive the divergence identity for the full energy and the variation formula along isometries. In \S\ref{sec:cheng} heat kernel localization and a Euclidean radial construction give Theorem~\ref{thm:A}. In \S\ref{sec:killing} we use a bounded positive supersolution to prove Theorem~\ref{thm:B} and estimate the remaining force after successive symmetries. In \S\ref{sec:equal} we prove Theorem~\ref{thm:C} by angular decomposition and comparison of the spherical standard deviation with the regular first radial mode.

\section{Bochner Identities for the Magnetic Equation}\label{sec:bochner}

Let $\nabla$ denote the Levi-Civita connection of $M$ and the induced connections on bundles over $M$. We write $\nabla^N$ for the connection of $N$ and use the curvature convention
\begin{equation}\label{eq:sign}
    R(U,V)W=\nabla_U\nabla_VW-\nabla_V\nabla_UW-\nabla_{[U,V]}W .
\end{equation}
Thus $\ip{R(U,V)V}{U}$ is the sectional curvature for orthonormal $U,V$. The Laplacian is $\Delta=\divg\nabla$, and the rough Laplacian on sections is $\Delta^f=\tr_g\nabla^2$. Indices $i,j$ run from $1$ to $n$ in a local orthonormal frame $\{e_i\}$ of $TM$. Norms of bundle-valued tensors are Hilbert--Schmidt norms unless an operator norm is indicated.

\subsection{The Lorentz Force and the Target Distance}\label{sec:target}

For a smooth closed two-form $F$ on $N$, its Lorentz force and its uniform bound are given by
\begin{equation}\label{eq:operator}
         h(\Phi U,V)=F(U,V),\qquad
         P=\sup_{q\in N}\|\Phi_q\|_{\op}.
\end{equation}
Both $\Phi$ and $\nabla^N_U\Phi$ are skew-adjoint for each $U$. Following \cite[Definition~2]{InoguchiMunteanu}, we call a smooth solution of \eqref{eq:mag} a magnetic map for $(\xi,F)$, where $\divg\xi=0$. We use the notation
\begin{equation}\label{eq:notation}
 f_i=df(e_i),\qquad S=\nabla df,\qquad
 \tau=\sum_i S(e_i,e_i),\qquad E=\sum_i|f_i|^2 .
\end{equation}
The tensor $S$ is symmetric. In particular, for a variation $f_t$ with variational field $V$ we have $\nabla_tdf_t(U)|_{t=0}=\nabla_UV$ whenever $U$ is independent of $t$.

When $F=d\omega$, we choose the sign of the potential term so that the usual exterior derivative and \eqref{eq:operator} give \eqref{eq:mag}. The functional is
\[
         \frac12\int_\Omega |df|^2\dvol-\int_\Omega\omega(df(\xi))\dvol
\]
on a relatively compact domain $\Omega$ with compactly supported variations. Indeed, differentiating the integrand of the second integral gives
\begin{align*}
 \left.\frac{d}{dt}\right|_{t=0}\omega(df_t(\xi))
    &=(\nabla^N_V\omega)(df(\xi))+\omega(\nabla_\xi V)\\
    &=d\omega(V,df(\xi))+\xi(\omega(V)).
\end{align*}
The last derivative integrates to zero. By \eqref{eq:operator}, the full first variation is the integral of $\ip{-\tau+\Phi(df(\xi))}{V}$. The differential identities for \eqref{eq:mag} require no choice of $\omega$.

For $p,q\in N$ let $D(p,q)=d_N(p,q)^2/2$, let $\log_p q=\exp_p^{-1}(q)$, and let $\PT_{pq}$ be parallel transport from $p$ to $q$ along the unique minimizing geodesic. We record the joint Hessian with both endpoints free.

\begin{lemma}\label{lem:hess}
The function $D$ is smooth on $N\times N$ and satisfies
\begin{equation}\label{eq:gradD}
  \nabla_1 D(p,q)=-\log_pq,\qquad
  \nabla_2 D(p,q)=\PT_{pq}\log_pq .
\end{equation}
For $U\in T_pN$ and $V\in T_qN$,
\begin{equation}\label{eq:joint}
 \Hess D_{(p,q)}((U,V),(U,V))\ge |V-\PT_{pq}U|^2 .
\end{equation}
Moreover, $\|d(\log_p)_q\|_{\op}\le1$.
\end{lemma}

\begin{proof}
The exponential map at each point is a diffeomorphism. Smooth dependence on the base point follows by applying the inverse function theorem to $(p,Z)\mapsto(p,\exp_p Z)$. For the geodesic $\gamma:[0,1]\to N$ from $p$ to $q$, its energy is $D(p,q)$. The first variation gives \eqref{eq:gradD}. Vary both endpoints along geodesics with initial velocities $U,V$, and write $J$ for the Jacobi field of the joining segments. The endpoint accelerations vanish. The second variation yields
\begin{align}
 \Hess D((U,V),(U,V))
   &=\int_0^1\left(|\nabla_tJ|^2-\ip{R^N(J,\dot\gamma)\dot\gamma}{J}\right)dt \notag\\
   &\ge\left|\int_0^1\PT_{\gamma(t)q}\nabla_tJ\,dt\right|^2
    =|V-\PT_{pq}U|^2 .\label{eq:index}
\end{align}
This also holds for a constant segment. If $J(0)=0$, the convexity of $|J|$ along $\gamma$ gives $|J(1)|\ge|\nabla_tJ(0)|$. Indeed, at points where $J\ne0$ the Jacobi equation implies
\[
      |J|(|J|)''=|\nabla_tJ|^2-(|J|')^2-\ip{R^N(J,\dot\gamma)\dot\gamma}{J}\ge0 .
\]
For a nontrivial field starting at zero this applies until any putative next zero and excludes that zero. Taking $J(1)=V$ proves the assertion about $\log_p$.
\end{proof}

For a fixed point $p$ the chain rule, \eqref{eq:gradD} and \eqref{eq:joint} give
\begin{equation}\label{eq:distance}
 \Delta D(p,f)\ge E+\ip{\nabla_2 D(p,f)}{\tau},\qquad
 |\nabla D(p,f)|\le d_N(p,f)\sqrt E .
\end{equation}
In particular, for any $d\ge0$ satisfying $|\tau|\le d\sqrt E$ on $B_{2R}(o)$,
\begin{equation}\label{eq:DYoung}
        \Delta D(p,f)\ge E-A(2R)d\sqrt E .
\end{equation}
For a solution of \eqref{eq:mag}, the choice $d=P|\xi|$ is available whenever $P<\infty$.

\subsection{The Full Energy in Divergence Form}\label{sec:full}

The right hand side of \eqref{eq:DYoung} involves only the size of $\tau$. To keep the same dependence in the differential inequality for $E$, define a vector field $Z$ by
\begin{equation}\label{eq:Z}
                 g(Z,U)=\ip{\tau}{df(U)} .
\end{equation}
The following identity holds without imposing \eqref{eq:mag}.

\begin{proposition}\label{prop:full}
For any smooth map between Riemannian manifolds,
\begin{align}
 \frac12\Delta E
    &=|S|^2+\sum_i\ip{df(\Ric_M^\sharp e_i)}{f_i}
       -\sum_{i,j}\ip{R^N(f_i,f_j)f_j}{f_i}\notag\\
    &\quad+\divg Z-|\tau|^2 .\label{eq:fullidentity}
\end{align}
Consequently, under $\Ric_M\ge0$, $\Sec_N\le0$ and $|\tau|\le d|df|$,
\begin{equation}\label{eq:full}
          \frac12\Delta E\ge |S|^2+\divg Z-d^2E,\qquad |Z|\le dE .
\end{equation}
\end{proposition}

\begin{proof}
In a frame parallel at the point of calculation, symmetry of $S$ and commutation of derivatives by \eqref{eq:sign} give
\[
 \sum_j(\nabla_{e_j}S)(e_i,e_j)
 =\nabla_{e_i}\tau-\sum_jR^N(f_i,f_j)f_j+df(\Ric_M^\sharp e_i).
\]
Pair with $f_i$ and sum. The left side gives $\tfrac12\Delta E-|S|^2$, and the tension term is $\divg Z-\ip{\tau}{\tr_g S}$. This proves \eqref{eq:fullidentity}. Diagonalizing $\Ric_M^\sharp$ and using $|Z|\le|\tau|\sqrt E$ yields \eqref{eq:full}.
\end{proof}

A cutoff in \eqref{eq:full} can be introduced using only first derivatives of that cutoff. This is useful on balls meeting the cut locus of their center.

\begin{lemma}\label{lem:localdiv}
Under the assumptions of \eqref{eq:full}, let $\chi$ be a nonnegative compactly supported Lipschitz function in the domain of $f$. Then in distributions,
\begin{equation}\label{eq:localdiv}
 \Delta(\chi^2E)\ge
 \divg(2\chi^2Z+2\chi E\nabla\chi)
              -4(\chi^2d^2+|\nabla\chi|^2)E .
\end{equation}
\end{lemma}

\begin{proof}
The product rule in divergence form gives
\begin{align*}
 \Delta(\chi^2E)
  &=\chi^2\Delta E+2\chi\ip{\nabla\chi}{\nabla E}
                       +\divg(2\chi E\nabla\chi),\\
 2\chi^2\divg Z&=\divg(2\chi^2Z)-4\chi\ip{\nabla\chi}{Z}.
\end{align*}
Since $|\nabla E|\le2\sqrt E|S|$, the terms without a divergence are bounded from below by
\begin{align*}
  &2\chi^2|S|^2-4\chi|\nabla\chi|\sqrt E|S|
                  -2\chi^2d^2E-4\chi|\nabla\chi|dE\\
  &\hspace{12mm}\ge -2|\nabla\chi|^2 E-4\chi^2d^2E-2|\nabla\chi|^2E .
\end{align*}
This proves \eqref{eq:localdiv}. Both product rules follow by testing against smooth functions.
\end{proof}

\subsection{Variations by Isometries Preserving the Source Field}\label{sec:flow}

For the directional energy we differentiate \eqref{eq:mag} along a Killing field. This retains the derivative of the Lorentz force. For a Killing field $X$ set
\begin{equation}\label{eq:VW}
 V=df(X),\qquad W=df(\xi),\qquad
 Q_V=-\sum_i\ip{R^N(V,f_i)f_i}{V}.
\end{equation}
We first keep the commutator with $\xi$ in the variation.

\begin{proposition}\label{prop:variation}
Let $f$ solve \eqref{eq:mag}. For every Killing field $X$,
\begin{align}
  \Delta^f V+\sum_i R^N(V,f_i)f_i
     &=(\nabla^N_V\Phi)W+\Phi\nabla_\xi V+\Phi\,df([X,\xi]), \label{eq:jac}\\
  \frac12\Delta|V|^2
     &=|\nabla V|^2+Q_V+\ip{(\nabla^N_V\Phi)W}{V}\notag\\
     &\quad+\ip{\Phi\nabla_\xi V}{V}+\ip{\Phi\,df([X,\xi])}{V}.
     \label{eq:directionid}
\end{align}
In particular the commutator term vanishes if $[X,\xi]=0$ or if $df([X,\xi])=0$.
\end{proposition}

\begin{proof}
Let $\psi_t$ be the local flow of $X$ and put $f_t=f\circ\psi_t$. The variation field is $V$. Naturality of the tension under source isometries implies
\begin{equation}\label{eq:pull}
        \tau_g(f_t)=\tau_g(f)\circ\psi_t
         =\Phi_{f_t}\big(df_t(\psi_t^*\xi)\big).
\end{equation}
Indeed, the image under $d\psi_t$ of an orthonormal frame is orthonormal and its covariant derivatives are transported by $d\psi_t$. At a fixed point choose the initial frame normal there and independent of $t$. Differentiating the trace of $\nabla df_t$ in the pullback bundle over the variation gives
\begin{align*}
  \left.\nabla_t\tau_g(f_t)\right|_{0}
     &=\sum_i\big(\nabla_{e_i}\nabla_{e_i}V-\nabla_{\nabla_{e_i}e_i}V
                       +R^N(V,f_i)f_i\big)\\
     &=\Delta^f V+\sum_iR^N(V,f_i)f_i .
\end{align*}
On the right hand side of \eqref{eq:pull}, $\partial_t(\psi_t^*\xi)|_0=[X,\xi]$. Thus
\[
  \left.\nabla_t\big(df_t(\psi_t^*\xi)\big)\right|_0
                =\nabla_\xi V+df([X,\xi]).
\]
Differentiation of $\Phi_{f_t}$ contributes $(\nabla^N_V\Phi)W$, proving \eqref{eq:jac}. Taking the scalar product with $V$ gives \eqref{eq:directionid}.
\end{proof}

There is a useful pointwise freedom in the two appearances of $\xi$ in \eqref{eq:jac}. Suppose $T_1,\ldots,T_m$ are smooth fields and $df(T_i)=0$ identically. By symmetry of $S$,
\begin{equation}\label{eq:shear}
 \nabla_{T_i}df(X)=\nabla_Xdf(T_i)+df([T_i,X])=df([T_i,X]).
\end{equation}
Consequently, if $df([T_i,X])=0$ as well, then at $x$,
\begin{equation}\label{eq:pointreplace}
       W=df_x(\xi(x)-v),\qquad
       \nabla_\xi V=\nabla_{\xi(x)-v}V,\qquad
       v\in\Span\{T_i(x)\}.
\end{equation}
The first identity in \eqref{eq:pointreplace} requires only $df(T_i)=0$. The bracket condition enters the second one. Neither identity involves derivatives of the coefficients of $v$, so the span may have variable rank.

\subsection{Target Curvature and the Derivative of the Magnetic Field}\label{sec:field}

To estimate the third term on the right of \eqref{eq:directionid}, assume that some $L\ge0$ satisfies
\begin{equation}\label{eq:curvfield}
 \abs{\ip{(\nabla^N_u\Phi)v}{u}}
       \le L\sqrt{-\Sec_N(u\wedge v)}
       \qquad (|u|=|v|=1,\ u\perp v).
\end{equation}
For vectors $V,W$ at the same target point define
\[
                 \RR(V,W)=-\ip{R^N(V,W)W}{V}.
\]
For fixed $V$ this is a nonnegative quadratic form in $W$. Its null space contains $V$.

\begin{lemma}\label{lem:curvature}
Under \eqref{eq:curvfield}, for every $V,W$ one has
\begin{equation}\label{eq:homogeneous}
     \abs{\ip{(\nabla^N_V\Phi)W}{V}}\le L|V|\sqrt{\RR(V,W)} .
\end{equation}
If $V=df(X)$ and $W=df(\xi)$, then for all $c\in\R$ and $v\in\ker df$,
\begin{equation}\label{eq:curvatureangle}
     \abs{\ip{(\nabla^N_V\Phi)W}{V}}
                  \le L|V|\,|\xi-v-cX|\sqrt{Q_V}.
\end{equation}
\end{lemma}

\begin{proof}
When $V\ne0$, subtract from $W$ its component parallel to $V$. This leaves both sides of \eqref{eq:homogeneous} unchanged by skew-adjointness and the curvature symmetries. If the remaining component $W^\perp$ is nonzero, apply \eqref{eq:curvfield} to $V/|V|,W^\perp/|W^\perp|$ and multiply by $|V|^2|W^\perp|$. The zero cases are immediate. For any $U\in T_xM$ choose $e_1=U/|U|$ if $U\ne0$. The summands of $Q_V$ are nonnegative, whence
\[
                  \RR(V,df(U))\le |U|^2 Q_V.
\]
Apply this with $U=\xi-v-cX$, since $df(U)=W-cV$.
\end{proof}

We allow different subspaces in these two estimates. At each point choose
\[
 \mathcal E_x\subseteq\mathcal H_x\subseteq\ker df_x,\qquad
                  \nabla_v V=0\quad(v\in\mathcal E_x).
\]
Only the smaller space is used to project the direction of covariant differentiation. Let $\zeta$ be the projection of $\xi$ onto $\mathcal E_x^\perp$ and put
\begin{equation}\label{eq:aX}
       a_X^2=P^2\dist_g(\xi,\mathcal E_x)^2+
                    L^2\dist_g(\xi,\mathcal H_x+\R X)^2 .
\end{equation}
The distances are assumed measurable. With both spaces zero we recover the coefficient of Theorem~\ref{thm:B}. In particular, $\mathcal E_x=0$ is allowed even if $\mathcal H_x$ is nontrivial.

\begin{proposition}\label{prop:kato}
Suppose that $P<\infty$, \eqref{eq:curvfield} holds, $X$ is Killing and $df([X,\xi])=0$. With $V$ and $a_X$ as above, one has
\begin{equation}\label{eq:dirweak}
                    \Delta |V|\ge-\tfrac14 a_X^2|V|
\end{equation}
in distributions. If $W$ is pointwise a multiple of $V$, the same assertion holds with $L=0$ in \eqref{eq:aX} and without \eqref{eq:curvfield}.
\end{proposition}

\begin{proof}
Taking the infimum over $v\in\mathcal H_x$ and $c\in\R$ in \eqref{eq:curvatureangle} and completing the square in $\sqrt{Q_V}$ gives
\begin{equation}\label{eq:completeQ}
 Q_V+\ip{(\nabla^N_V\Phi)W}{V}
     \ge-\tfrac14 L^2\dist_g(\xi,\mathcal H_x+\R X)^2|V|^2 .
\end{equation}
For the first derivative term set
\[
               D^\zeta_U V=\nabla_U V-\tfrac12 g(U,\zeta)\Phi V .
\]
Pointwise expansion and $\nabla_\zeta V=\nabla_\xi V$ give
\begin{align}
 |D^\zeta V|^2
    &=|\nabla V|^2-\ip{\nabla_\zeta V}{\Phi V}
                      +\tfrac14|\zeta|^2|\Phi V|^2\notag\\
    &=|\nabla V|^2+\ip{\Phi\nabla_\xi V}{V}
                      +\tfrac14|\zeta|^2|\Phi V|^2 .\label{eq:completeD}
\end{align}
Inserting \eqref{eq:completeQ} and \eqref{eq:completeD} into the identity \eqref{eq:directionid} of Proposition~\ref{prop:variation} proves
\begin{equation}\label{eq:dirsquare}
       \tfrac12\Delta |V|^2\ge |D^\zeta V|^2-\tfrac14a_X^2|V|^2 .
\end{equation}
Only the pointwise expression for $D^\zeta$ enters. For $v_\eps=(|V|^2+\eps^2)^{1/2}$ skew-adjointness gives
\[
 e_i(v_\eps)=\frac{\ip{D^\zeta_{e_i}V}{V}}{v_\eps},\qquad
                  |\nabla v_\eps|\le |D^\zeta V|.
\]
Hence $v_\eps\Delta v_\eps=\tfrac12\Delta |V|^2-|\nabla v_\eps|^2\ge-a_X^2|V|^2/4$. Divide by $v_\eps$ and let $\eps\downarrow0$ against a nonnegative test function. The coefficient in \eqref{eq:aX} is locally bounded. This proves \eqref{eq:dirweak}. If $W$ is a multiple of $V$, then $\ip{(\nabla^N_V\Phi)W}{V}=0$ and \eqref{eq:completeQ} holds with zero right hand side.
\end{proof}

The curvature restriction can also be read directly in terms of the two-form. For fixed $p\in N$ let $T(U,V,Z)=(\nabla^N_UF)(V,Z)$ at $p$. Then $T$ is skew in the last two variables, and closedness gives
\begin{equation}\label{eq:cyclic}
                 T(U,V,Z)+T(V,Z,U)+T(Z,U,V)=0 .
\end{equation}
Let $E\subseteq T_pN$ be a subspace on which all sectional curvatures vanish. By \eqref{eq:homogeneous}, $T(U,V,U)=0$ for $U,V\in E$. Polarization in $U$ makes the restriction of $T$ to $E^3$ skew in its first and third variables as well. It is therefore alternating, and \eqref{eq:cyclic} gives $3T|_{E^3}=0$. This proves parallelism of $F$ on a flat target. More generally, the pullback of $F$ to any totally geodesic Euclidean flat is parallel, since its tangent planes have zero ambient sectional curvature by the Gauss equation. At this stage $\Phi$ may still have a normal component on tangent vectors to the flat.

\section{Cheng Estimates under Integral Bounds on the Magnetic Force}\label{sec:cheng}

We pass from \eqref{eq:localdiv} to a pointwise estimate using a heat average at a radius chosen from the energy. The local integral bounds in \S\ref{sec:heat} control the error of this averaging in \S\ref{sec:inverse}. Sections~\ref{sec:endpoint} and~\ref{sec:radial} relate the resulting condition to the Lorentz endpoint and determine the radial upper bounds for which rigidity holds uniformly in the direction of the field.

\subsection{Local Energy Bounds and Heat Kernel Localization}\label{sec:heat}

Write $d\mu$ for Riemannian volume, $V(x,r)=\mu(B_r(x))$ and $\Avg_B u=\mu(B)^{-1}\int_Bu\dvol$. For a finite image radius $A=A(2R)$, integration of \eqref{eq:DYoung} gives the following bound.

\begin{lemma}\label{lem:energy}
Let $|\tau|\le d|df|$ on $B_{2R}(o)$. Every compactly supported Lipschitz function $\eta$ in this ball satisfies
\begin{equation}\label{eq:cacc}
         \int\eta^2 E\dvol
              \le 8 A^2\int|\nabla\eta|^2\dvol+2 A^2\int\eta^2d^2\dvol .
\end{equation}
More generally, if $|\tau|\le d\sqrt{E+\lambda^2}$ for a constant $\lambda\ge0$, then $G=E+\lambda^2$ satisfies
\begin{equation}\label{eq:caccG}
 \int\eta^2G\dvol\le
      8 A^2\int|\nabla\eta|^2\dvol+2A^2\int\eta^2d^2\dvol
                         +2\lambda^2\int\eta^2\dvol .
\end{equation}
\end{lemma}

\begin{proof}
By \eqref{eq:distance},
\begin{align*}
 \int\eta^2G\dvol
 &\le \lambda^2\int\eta^2\dvol
       +2A\int|\eta||\nabla\eta|\sqrt G\dvol
       + A\int\eta^2d\sqrt G\dvol\\
 &\le \lambda^2\int\eta^2\dvol+\tfrac12\int\eta^2G\dvol
       +4A^2\int|\nabla\eta|^2\dvol+A^2\int\eta^2d^2\dvol .
\end{align*}
Absorption gives \eqref{eq:caccG}, and $\lambda=0$ gives \eqref{eq:cacc}.
\end{proof}

Let $p_t(x,y)$ be the minimal heat kernel with generator $\Delta$. Recall the potentials used in the local estimate. For $d\in L^2_{\rm loc}(B_{2R}(o))$ set
\begin{equation}\label{eq:D}
 \D_R(d)=\sup_{x\in M}\int_0^{R^2}
       \big[P_t(d^2\one_{B_{2R}(o)})(x)\big]^{1/2}\frac{dt}{\sqrt t}.
\end{equation}
The product in \eqref{eq:D} denotes extension by zero. For a function on $M$ we put
\begin{equation}\label{eq:Dinf}
  \D_\infty(d)=\sup_{x\in M}\int_0^\infty
                          \big[P_t(d^2)(x)\big]^{1/2}\frac{dt}{\sqrt t}.
\end{equation}
Both expressions are subadditive by the triangle inequality in $L^2(p_t(x,\cdot)d\mu)$. For constants $C_n,c_n>0$ depending only on dimension, we use
\begin{equation}\label{eq:gauss}
 \frac{c_n}{V(x,\sqrt t)}e^{-C_n d_M(x,y)^2/t}
 \le p_t(x,y)\le
 \frac{C_n}{V(x,\sqrt t)}e^{-c_n d_M(x,y)^2/t}.
\end{equation}
Indeed, conservation of mass and the two-sided Gaussian bounds with volume factor $(V(x,\sqrt t)V(y,\sqrt t))^{-1/2}$ follow from \cite[Theorem~3.4 and (7.58)--(7.59)]{Grigoryan}. Bishop--Gromov comparison bounds the ratio of the two volumes in either order by $(1+d_M(x,y)/\sqrt t)^n$, which can be absorbed into the Gaussian. The divergence term in \eqref{eq:localdiv} also requires the following integrated estimate.

\begin{lemma}[{cf.~\cite[Theorem~1.3\textup{(i)}]{LiYau}}]\label{lem:heat}
For fixed $x$, the function $t^{n/2}p_t(x,y)$ is nondecreasing in $t$ at every $y$. For almost every $t>0$,
\begin{equation}\label{eq:fisher}
        \int_M |\nabla_y\log p_t(x,y)|^2p_t(x,y)\,d\mu(y)\le \frac{n}{2t}.
\end{equation}
In particular, for a compactly supported square integrable vector field $B$,
\begin{equation}\label{eq:divheat}
 \abs{\int_M\ip{\nabla_y p_t(x,y)}{B(y)}\,d\mu(y)}
                      \le \left(\frac{n}{2t}\right)^{1/2}(P_t|B|^2(x))^{1/2}.
\end{equation}
\end{lemma}

\begin{proof}
Apply the differential Li--Yau inequality with zero potential to $p_t(x,\cdot)$,
\[
        |\nabla_y\log p_t|^2-\partial_t\log p_t\le\frac{n}{2t}.
\]
The time monotonicity follows by dropping the first term. Multiply by $p_t$ and a nonnegative compactly supported cutoff $\chi_j\uparrow1$, and integrate in $y$ and $t\in[t_1,t_2]$ with $0<t_1<t_2$. The time derivative contributes $P_{t_2}\chi_j(x)-P_{t_1}\chi_j(x)$, which tends to zero by conservation of mass. Monotone convergence bounds the time integral of the left side of \eqref{eq:fisher} by $(n/2)\log(t_2/t_1)$. Differentiation of integrals gives \eqref{eq:fisher}, and Cauchy--Schwarz with the heat kernel measure proves \eqref{eq:divheat}.
\end{proof}

The same time monotonicity allows one to control a quadratic error by the square of \eqref{eq:D}.

\begin{lemma}\label{lem:heatmass}
Put $D_R=\D_R(d)<\infty$ and $H_x(t)=P_t(d^2\one_{B_{2R}(o)})(x)$. Then
\begin{equation}\label{eq:heatmass}
  \sup_{0<t\le R^2/2}\sqrt{tH_x(t)}\le C_nD_R,\qquad
       \int_0^{R^2/2} H_x(t)\,dt\le C_nD_R^2 .
\end{equation}
For $0<r\le R/2$ with $B_{2r}(x)\subset B_{2R}(o)$,
\begin{equation}\label{eq:massball}
                 r^2\Avg_{B_{2r}(x)}d^2\le C_n D_R^2 .
\end{equation}
\end{lemma}

\begin{proof}
For $0<t\le s\le 2t\le R^2$, Lemma~\ref{lem:heat} gives $H_x(s)\ge2^{-n/2}H_x(t)$. Thus
\[
 D_R\ge\int_t^{2t}\sqrt{H_x(s)}\,\frac{ds}{\sqrt s}
                       \ge c_n\sqrt{tH_x(t)} .
\]
Writing $H_x(t)=\sqrt{tH_x(t)}\sqrt{H_x(t)}/\sqrt t$ proves the second inequality. At $t=r^2$ the lower estimate in \eqref{eq:gauss} is at least $c_n/V(x,r)$ throughout $B_{2r}(x)$. Hence $H_x(r^2)\ge c_n\Avg_{B_{2r}(x)}d^2$, as desired. These arguments apply first to bounded truncations of the extended coefficient and then by monotone convergence.
\end{proof}

\subsection{The Inverse-Radius Gradient Estimate}\label{sec:inverse}

We use the divergence estimate \eqref{eq:divheat} at a point near which the energy is bounded by a fixed multiple of its central value. A constant added to $E$ permits an inhomogeneous term in the tension bound.

\begin{lemma}\label{lem:point}
Let $G=E+\lambda^2$ with $\lambda\ge0$ and $|\tau|\le d\sqrt G$ on $B_{2R}(o)$. Suppose that $B_{2r}(x)\subset B_{2R}(o)$, $r\le R/2$ and $\sup_{B_{2r}(x)}G\le4G(x)$. For $0<\sigma\le1/2$ one has
\begin{equation}\label{eq:point}
 G(x)\le C_n\sigma^{-n}\Avg_{B_r(x)}G+
 C_n\big(\D_R(d)+\D_R(d)^2+\sigma+\sigma^2\big)G(x).
\end{equation}
\end{lemma}

\begin{proof}
Since $\Delta G=\Delta E$, $|Z|\le dG$ and $|\nabla G|\le2\sqrt G|S|$, the proof of Lemma~\ref{lem:localdiv} applies to $G$. Take $\chi$ supported in $B_r(x)$, equal to one on $B_{r/2}(x)$, with $0\le\chi\le1$ and $|\nabla\chi|\le4/r$. Put
\[
 U=\chi^2G,\qquad B=2\chi^2Z+2\chi G\nabla\chi,\qquad
 J=4(\chi^2d^2+|\nabla\chi|^2)G.
\]
After extension by zero, $\Delta U\ge\divg B-J$ on $M$. For $T=\sigma^2r^2$, integration of the heat equation gives
\begin{equation}\label{eq:duhamel}
 U(x)\le P_TU(x)+\int_0^T\!\int_M\ip{\nabla_y p_t(x,y)}{B(y)}\,d\mu(y)\,dt
                         +\int_0^T P_tJ(x)\,dt .
\end{equation}
To justify this formula, first integrate $\partial_tP_tU=P_t\Delta U$ from $s>0$ to $T$. In the distributional inequality one may multiply $p_t(x,\cdot)$ by a smooth cutoff identically one on a neighborhood of all three supports. The bounds below give integrability at $t=0$, and $P_sU(x)\to U(x)$ by continuity.

By \eqref{eq:gauss} and volume comparison,
\begin{equation}\label{eq:averageT}
          P_TU(x)\le\frac{C_n}{V(x,\sigma r)}\int_{B_r(x)}G\dvol
                        \le C_n\sigma^{-n}\Avg_{B_r(x)}G .
\end{equation}
Write $G_*=G(x)$. The pointwise bound on $B_{2r}(x)$ and $P_t1=1$ imply
\begin{align*}
         (P_t|B|^2(x))^{1/2}&\le C G_*(\sqrt{H_x(t)}+r^{-1}),\\
                       P_tJ(x)&\le C G_*(H_x(t)+r^{-2}) .
\end{align*}
Applying \eqref{eq:divheat}, we bound the absolute value of the divergence term in \eqref{eq:duhamel} by
\begin{align*}
        C_nG_*\int_0^T\big(\sqrt{H_x(t)}+r^{-1}\big)\frac{dt}{\sqrt t}
                 &\le C_nG_*\big(\D_R(d)+\sigma\big).
\end{align*}
The last integral in \eqref{eq:duhamel} is at most $C_nG_*(\D_R(d)^2+\sigma^2)$ by Lemma~\ref{lem:heatmass}. Together with \eqref{eq:averageT} this proves \eqref{eq:point}.
\end{proof}

We now choose the point and scale simultaneously. The use of a shrinking radius avoids any bound for $df$ at the outer boundary.

\begin{theorem}\label{thm:local}
Let $d$ and $e$ be nonnegative locally square integrable functions on $B_{2R}(o)$. Suppose that a smooth map $f:B_{2R}(o)\to N$ satisfies
\begin{equation}\label{eq:inhom}
                    |\tau_g(f)|\le d|df|+e
\end{equation}
almost everywhere. If $\D_R(d)\le\eps_n$ and $\D_R(e)<\infty$, then
\begin{equation}\label{eq:inhomest}
          \sup_{B_R(o)}|df|\le C_n\left(\frac{A(2R)}R+\D_R(e)\right).
\end{equation}
The constants are independent of the target dimension.
\end{theorem}

\begin{proof}
We may assume $A(2R)<\infty$. First let $|\tau|\le d_1\sqrt{G}$, $G=E+\lambda^2$, with $\D_R(d_1)\le2\eps_n$. On $\overline B_{3R/2}(o)$ maximize
\[
         \ell(y)^2G(y),\qquad \ell(y)=3R/2-d_M(o,y).
\]
A positive maximum occurs at an interior point $x$ by compactness. If the maximum is zero the estimate is immediate. Set $r=\ell(x)/4$. Then $r\le3R/8$ and $\ell(y)\ge\ell(x)/2$ on $B_{2r}(x)$, so
\begin{equation}\label{eq:pointpick}
           B_{2r}(x)\subset B_{3R/2}(o),\qquad
                       \sup_{B_{2r}(x)}G\le4G(x).
\end{equation}
Choose $\sigma$ so small that $C_n(\sigma+\sigma^2)\le1/4$ in \eqref{eq:point}. Next fix $\eps_n\le1$ so that $C_n(2\eps_n+4\eps_n^2)\le1/4$. Lemma~\ref{lem:point} now gives
\[
                          G(x)\le C_n\Avg_{B_r(x)}G .
\]
Choose $\eta$ supported in $B_{2r}(x)$, with $\eta=1$ on $B_r(x)$, $0\le\eta\le1$ and $|\nabla\eta|\le2/r$. Applying \eqref{eq:caccG} and volume doubling yields
\begin{align}
   G(x)&\le C_n\left[A(2R)^2\left(r^{-2}+\Avg_{B_{2r}(x)}d_1^2\right)
                            +\lambda^2\right]\notag\\
        &\le C_n\left[A(2R)^2r^{-2}+\lambda^2\right],\label{eq:atmax}
\end{align}
where the last bound follows from \eqref{eq:massball}. For every $y\in B_R(o)$ the maximality gives $R^2G(y)/4\le16r^2G(x)$. It follows that
\begin{equation}\label{eq:shifted}
                     \sup_{B_R(o)}\sqrt G\le C_n(A(2R)/R+\lambda).
\end{equation}

Under \eqref{eq:inhom} take any $\lambda>\D_R(e)/\eps_n$ and put $d_1=d+e/\lambda$. Then $|\tau|\le d_1\sqrt{G}$ and $\D_R(d_1)\le2\eps_n$. Letting $\lambda\downarrow\D_R(e)/\eps_n$ in \eqref{eq:shifted} proves \eqref{eq:inhomest}.
\end{proof}

\subsection{Sublinear Growth and the Lorentz Endpoint}\label{sec:endpoint}

In \eqref{eq:inhomest} the term $\D_R(e)$ measures an additive error in the tension. For the homogeneous inequality it vanishes. In this case \eqref{eq:shifted} gives a global conclusion by taking $R$ to infinity.

\begin{corollary}\label{cor:small}
Suppose that $f:M\to N$ is smooth, $|\tau_g(f)|\le d|df|$ and $\D_\infty(d)\le\eps_n$. If $\liminf_{R\to\infty}A(R)/R=0$, then $f$ is constant.
\end{corollary}

\begin{proof}
Take $R_j\to\infty$ so that $A(2R_j)/R_j\to0$. Since $\D_{R_j}(d)\le\D_\infty(d)$, Theorem~\ref{thm:local} gives $df(x)=0$ for every fixed $x\in M$. Connectedness proves the assertion.
\end{proof}

For comparison with the potential of Duzaar and Mingione \cite[(1.11)--(1.12), Theorem~1.3]{DuzaarMingione}, one can replace the heat averages in \eqref{eq:Dinf} by quadratic averages on balls. The latter description also makes the contribution of each dyadic annulus in scale explicit.

\begin{proposition}\label{prop:balls}
For $d\in L^2_{\rm loc}(M)$, set
\[
     J(d)=\sup_{x\in M}\int_0^\infty
                           \left(\Avg_{B_\rho(x)}d^2\right)^{1/2}d\rho .
\]
Then $c_nJ(d)\le\D_\infty(d)\le C_nJ(d)$. For fixed $x$ the integral defining $J$ is comparable to
\begin{equation}\label{eq:dyadic}
             \sum_{j\in\mathbb Z}2^j
                        \left(\Avg_{B_{2^j}(x)}d^2\right)^{1/2}.
\end{equation}
\end{proposition}

\begin{proof}
Substitute $t=\rho^2$ in \eqref{eq:Dinf}. The lower bound in \eqref{eq:gauss} restricted to $B_\rho(x)$ gives one inequality. For the other, split the heat integral into $B_\rho(x)$ and the annuli $B_{2^j\rho}(x)\setminus B_{2^{j-1}\rho}(x)$, $j\ge1$. From the upper bound and doubling,
\[
  \big(P_{\rho^2}d^2(x)\big)^{1/2}
     \le C_n\sum_{j\ge0}2^{jn/2}e^{-c_n4^j}
                     \left(\Avg_{B_{2^j\rho}(x)}d^2\right)^{1/2}.
\]
Integration and the change of variable $s=2^j\rho$ give the desired upper bound. Finally, on $[2^j,2^{j+1}]$ the integral of the quadratic average to the power $1/2$ is bounded below by $c_n$ times the $j$th summand in \eqref{eq:dyadic} and above by $C_n$ times the next summand. This follows by inclusion of balls and doubling.
\end{proof}

\begin{remark}\label{rem:replacement}
Han and Wang \cite[Definition~1.1, Theorem~1.2 and (56)]{HanWang} bound the differential by the oscillation divided by the radius and a sum of normalized replacement defects. To compare the scales, take $B=B_\rho(x)$ with $f$ smooth on a neighborhood of $\overline B$. Let $h=\exp_f J$ with $J\in W^{1,2}_0(B,f^*TN)\cap L^\infty$. For $\mathscr E(f;B)=\tfrac12\int_B|df|^2\dvol$ we claim
\begin{equation}\label{eq:replacement}
       \mathscr E(f;B)-\mathscr E(h;B)
                     \le C_n\rho^2\int_B|\tau_g(f)|^2\dvol .
\end{equation}
First take $J$ smooth and compactly supported in $B$. Along $F_t=\exp_f(tJ)$ the speed is $v=|J|=d_N(f,h)$. The second variation is at least $\int_B|\nabla v|^2\dvol$ by nonpositive curvature and $|\nabla v|\le|\nabla\partial_tF_t|$. Integrating twice and using the first variation at zero gives
\[
 \mathscr E(f;B)-\mathscr E(h;B)
 \le\|\tau_g(f)\|_2\|v\|_2-\tfrac12\|\nabla v\|_2^2 .
\]
For the zero extension, $c_n\|v\|_2^2\le\ip{v}{(1-P_{\rho^2})v}_{L^2}\le\rho^2\|\nabla v\|_2^2$. Indeed, a ball of radius $\rho$ centered at distance $3\rho$ along a ray from $x$ receives heat mass at least $c_n$ from every point of $B$ by \eqref{eq:gauss} and volume comparison. Use symmetry and conservation for the lower bound and $1-e^{-s}\le s$ for the upper bound. Optimization gives \eqref{eq:replacement}.

For general $J$ as above, approximate strongly in $W^{1,2}$ by smooth compactly supported sections with a common uniform bound. Such approximants follow by composing a smooth approximating sequence with a smooth fiberwise truncation equal to the identity on $|J|\le\|J\|_\infty+1$. The chain rule and dominated convergence along an almost everywhere convergent subsequence give strong convergence after truncation and after applying $\exp_f$, whose derivatives are bounded on the relevant compact set. This proves \eqref{eq:replacement} without boundary regularity.

For an energy-minimizing replacement of $f$ in this class, the square root of the gap divided by $\mu(B)^{1/2}$ is at most $C_n\sup_B|df|\,\rho(\Avg_B d^2)^{1/2}$ when $|\tau|\le d|df|$. These are precisely the scale factors in \eqref{eq:dyadic}, up to the gradient bound. The proof of Theorem~\ref{thm:local} works directly with the Riemannian energy and is independent of the normalization of metric Sobolev energy.
\end{remark}

An endpoint bound is available whenever the heat kernel has a uniform power upper bound. In particular the dimension in this bound may be that of a factor on which the coefficient depends.

\begin{proposition}\label{prop:lorentz}
Suppose that $\sup_{x,y}p_t(x,y)\le C_0t^{-m/2}$ for all $t>0$ with $m>2$. With the distribution function convention
\begin{equation}\label{eq:lorentz}
       \|d\|_{m,1}=\int_0^\infty \mu(\{|d|>\lambda\})^{1/m}\,d\lambda ,
\end{equation}
one has $\D_\infty(d)\le C(m,C_0)\|d\|_{m,1}$. On $\R^m\times\R^k$ the same bound holds for $d(y,s)=d_0(y)$ with $\|d_0\|_{m,1}$ taken on $\R^m$.
\end{proposition}

\begin{proof}
For a measurable set $U$ of finite volume, conservation of mass gives
\[
        (P_t\one_U(x))^{1/2}\le\min\{1,C_0^{1/2}\mu(U)^{1/2}t^{-m/4}\}.
\]
When $\mu(U)>0$, split the time integral at $t_0=(C_0\mu(U))^{2/m}$. Then
\begin{align*}
  \int_0^\infty(P_t\one_U(x))^{1/2}\frac{dt}{\sqrt t}
   &\le 2\sqrt{t_0}
       +C_0^{1/2}\mu(U)^{1/2}\int_{t_0}^\infty t^{-(m+2)/4}\,dt\\
   &\le C(m,C_0)\mu(U)^{1/m}.
\end{align*}
The null set case is immediate. Write $|d|=\int_0^\infty\one_{\{|d|>\lambda\}}\,d\lambda$. Minkowski's inequality at each $x,t$ gives
\[
          (P_t d^2(x))^{1/2}\le
               \int_0^\infty(P_t\one_{\{|d|>\lambda\}}(x))^{1/2}\,d\lambda .
\]
Tonelli's theorem proves the first assertion. In the product case the Euclidean heat kernel factors, and integration over the second factor gives one.
\end{proof}

For $\R^n$, $n\ge3$, Proposition~\ref{prop:lorentz} and Corollary~\ref{cor:small} give rigidity for sufficiently small $\|P|\xi|\|_{n,1}$. For a radial nonincreasing coefficient there is an exact expression for this norm. Denote by $\omega_n$ the volume of the unit ball in $\R^n$. Superlevel sets of $g_0(|x|)$ are balls up to null sets, so layer integration on the half-line gives
\begin{equation}\label{eq:radnorm}
              \|g_0(|\cdot|)\|_{n,1}=\omega_n^{1/n}\int_0^\infty g_0(r)\,dr .
\end{equation}
This proves the sufficient part of the uniform criterion. Necessity requires a field and a solution within each divergent class.

\subsection{Uniform Rigidity under Radial Bounds}\label{sec:radial}

The divergence in \eqref{eq:radnorm} can be retained while keeping the coefficient below a small multiple of $r^{-1}$. We first give a scalar calculation for radial factors, including signed coefficients.

\begin{lemma}\label{lem:riccati}
Let $m>1$ and let $q$ be continuous on $(0,\infty)$ and zero near $0$. Suppose that $|rq(r)|\le m/2-1/4$. Let $u=1$ near zero and solve
\begin{equation}\label{eq:radode}
               u''+\frac{m+1}{r}u'+\frac{q(r)}r u=0 .
\end{equation}
Then $u$ is positive on $(0,\infty)$ and $|ru'/u|\le1/2$. If $q\ge0$ and $\int_0^\infty q=\infty$, then $u(r)\to0$. If $\int_0^\infty r q(r)^2\,dr<\infty$, then for some $C>0$,
\begin{equation}\label{eq:radasym}
              u(r)=(C+o(1))\exp\left(-\frac1m\int_0^r q(\rho)\,d\rho\right).
\end{equation}
\end{lemma}

\begin{proof}
Set $t=\log r$, $Q(t)=e^tq(e^t)$ and solve
\begin{equation}\label{eq:H}
                 \dot H=H^2-mH+Q,\qquad H(t)=0\quad(t\ll0).
\end{equation}
The right side is nonpositive at $1/2$ and positive at $-1/2$, so comparison keeps $H$ in $[-1/2,1/2]$ for all time. Hence
\[
                   u(r)=\exp\left(-\int_{-\infty}^{\log r} H(t)\,dt\right)
\]
is positive and solves \eqref{eq:radode}. Uniqueness on compact subintervals away from zero identifies it with the normalized solution. Integrating \eqref{eq:H} gives
\begin{equation}\label{eq:Hintegral}
      m\int_{-\infty}^t H(s)\,ds
           =\int_0^{e^t}q(\rho)\,d\rho+\int_{-\infty}^t H(s)^2\,ds-H(t).
\end{equation}
In the nonnegative divergent case the right side tends to $+\infty$.

For the last assertion, $Q\in L^2(\R)$ and multiplication of \eqref{eq:H} by $H$ yields
\[
 \frac12\frac{d}{dt}H^2+(m-\tfrac12)H^2\le |QH|
                  \le\tfrac12(m-\tfrac12)H^2+\frac{Q^2}{2m-1}.
\]
It follows that $H\in L^2(\R)$. Equation~\eqref{eq:H} and boundedness give $\dot H\in L^2(\R)$, so $(H^2)'$ is integrable and $H(t)\to0$ at $+\infty$. Formula~\eqref{eq:Hintegral} gives \eqref{eq:radasym} with $C=\exp(-\|H\|_2^2/m)$.
\end{proof}

We choose a rotation in just one coordinate plane. Its length is at most $r$ in every dimension.

\begin{proposition}\label{prop:counter}
Let $n\ge3$ and $g_0$ be as in Theorem~\ref{thm:A}\textup{(ii)}. If $\int_0^\infty g_0=\infty$, for every $\eps>0$ there is a smooth divergence-free $\xi$ on $\R^n$, zero in a neighborhood of the origin, such that
\[
              |\xi(x)|\le\eps g_0(|x|),\qquad |x||\xi(x)|\le\eps
\]
and \eqref{eq:mag} admits a nonconstant sublinear entire solution into $\C$ with $\Phi=i$.
\end{proposition}

\begin{proof}
Take a smooth cutoff $\zeta$ with values in $[0,1]$, zero on $[0,1]$ and one on $[2,\infty)$. For $0<c<\min\{\eps,1/2\}$ put
\begin{equation}\label{eq:qcut}
             q(r)=\frac{c\zeta(r)g_0(r)}{1+rg_0(r)}.
\end{equation}
Then $rq\le c$ and $q\le c g_0$. To check divergence, let $a_j=2^jg_0(2^j)$ for $j\ge1$. Monotonicity gives $\int_{2^j}^{2^{j+1}}g_0\le a_j$, hence $\sum a_j=\infty$. On $[2^{j-1},2^j]$ with $j\ge2$ the function $s/(1+rs)$ increases with $s$ and decreases with $r$. It follows that
\[
               \int_{2^{j-1}}^{2^j}q(r)\,dr
                       \ge \frac c2\frac{a_j}{1+a_j}.
\]
The last series diverges, whether infinitely many $a_j$ exceed one or all sufficiently late $a_j$ are at most one.

Let $Y_0=x_1\partial_2-x_2\partial_1$ and $\xi=q(r)Y_0/r$ for $r=|x|>0$, extended by zero. Since $Y_0r=0$ and $\divg Y_0=0$, the field is divergence-free and has the stated bounds. Define
\[
                     f(x)=(x_1+ix_2)u(r),
\]
where $u$ solves \eqref{eq:radode} with $m=n$ and coefficient \eqref{eq:qcut}. The map agrees with a linear function near zero. Direct differentiation gives
\begin{align*}
   \Delta f&=(x_1+ix_2)\left(u''+\frac{n+1}{r}u'\right)
                               =-\frac{q(r)}r f,\\
   i\,df(\xi)&=i\,\frac{q(r)}r Y_0f=-\frac{q(r)}r f .
\end{align*}
Lemma~\ref{lem:riccati} gives $u(r)\to0$. For every $R>R_0$,
\[
  R^{-1}\sup_{|x|\le R}|f(x)|
       \le R^{-1}\sup_{r\le R_0}r|u(r)|+\sup_{r\ge R_0}|u(r)|.
\]
Taking $R\to\infty$ and then $R_0\to\infty$ proves \eqref{eq:sub}.
\end{proof}

\begin{example}\label{ex:log}
For $g_0(r)=(1+r)^{-1}\log^{-\gamma}(e+r)$, $\gamma\ge0$, the integral in \eqref{eq:radnorm} is finite exactly for $\gamma>1$. At $\gamma=1$ the tail also satisfies $\int_2^\infty rg_0(r)^2\,dr<\infty$. For \eqref{eq:qcut}, $q(r)-cg_0(r)$ is absolutely integrable on $[2,\infty)$ since its absolute value is bounded by $crg_0(r)^2$. Thus \eqref{eq:radasym} gives $u(r)\sim C'(\log r)^{-c/n}$ with $C'>0$. In particular the failure of rigidity persists for arbitrarily small $c>0$ at the endpoint.
\end{example}

\begin{proof}[Proof of Theorem~\ref{thm:A}]
Part~\textup{(i)} follows from Theorem~\ref{thm:local} with $e=0$ and Corollary~\ref{cor:small}. For part~\textup{(ii)} apply Proposition~\ref{prop:lorentz} and \eqref{eq:radnorm} to $d=P|\xi|$ for sufficiency and Proposition~\ref{prop:counter} for necessity.
\end{proof}

\section{Sublinear Rigidity Along Killing Flows}\label{sec:killing}

The estimate \eqref{eq:dirweak} involves a zeroth-order term. In \S\ref{sec:supersolution} we remove it by a positive supersolution. The resulting estimate in \S\ref{sec:vanish} controls one derivative of the map. In \S\ref{sec:remaining} we apply the estimate successively and use the distance to the eliminated directions in the tension bound. Section~\ref{sec:variable} treats invariant coefficients and the dependence on the target field.

\subsection{Positive Supersolutions and Directional Estimates}\label{sec:supersolution}

For a nonnegative locally bounded measurable function $a$ on $M$ put
\begin{equation}\label{eq:K}
        U_a(x)=\int_0^\infty P_t(a^2)(x)\,dt,\qquad
        \K(a)=\sup_{x\in M}U_a(x).
\end{equation}
The proof of \eqref{eq:heatmass}, applied on the full time interval, gives
\begin{equation}\label{eq:DK}
                \K(a)\le C_n\D_\infty(a)^2 .
\end{equation}
The converse for finiteness fails even for coefficients independent of a Euclidean factor. There is also a volume restriction on the use of $\K$. If $\int_1^\infty r/V(o,r)\,dr=\infty$, then $\K(a)=\infty$ for every $a$ nonzero on a set of positive measure. Indeed, on a fixed ball about $o$ carrying positive $a^2$ mass, \eqref{eq:gauss} gives $P_t(a^2)(o)\ge c/V(o,\sqrt t)$ for all large $t$. Integrating in time proves the assertion.

We first isolate the two consequences of the same positive supersolution. A bound for its oscillation gives a mean value inequality, whereas its positivity gives a quadratic form bound.

\begin{lemma}\label{lem:gauge}
If $k_0=\K(a)<4$, there is a positive function $h_0\in W^{2,p}_{\rm loc}(M)$ for every finite $p>1$ such that
\begin{equation}\label{eq:h}
 1\le h_0\le\frac4{4-k_0},\qquad -\Delta h_0\ge\frac{a^2}{4}h_0.
\end{equation}
For any positive weak supersolution of the second inequality with the indicated local regularity and locally bounded reciprocal, one has
\begin{equation}\label{eq:form}
            \int_M a^2\eta^2\dvol\le4\int_M|\nabla\eta|^2\dvol
\end{equation}
for all compactly supported Lipschitz functions $\eta$.
\end{lemma}

\begin{proof}
Take a smooth relatively compact exhaustion $\Omega_j$ of $M$ and solve
\[
           -\Delta U_j=a^2\quad\text{in }\Omega_j,\qquad
                          U_j|_{\partial\Omega_j}=0 .
\]
The Dirichlet solution is the integral from zero to infinity of the Dirichlet heat evolution of $a^2$ on $\Omega_j$. Indeed, integration up to time $T$ gives a right hand side $a^2-P_T^{\Omega_j}(a^2)$, and the second term tends to zero in $L^2(\Omega_j)$ by the positive first Dirichlet eigenvalue. Positivity and domain monotonicity of the Dirichlet kernels give
\[
                   0\le U_j\le U_{j+1}\le U_a\le k_0
                   \qquad\text{on }\Omega_j .
\]
The limit $U$ solves $-\Delta U=a^2$ in distributions, by testing on compact subsets. Interior elliptic regularity gives $U\in W^{2,p}_{\rm loc}$ for all finite $p>1$. In particular the continuous representative satisfies $0\le U\le k_0$. Taking $h_0=1+U/(4-k_0)$ gives
\[
       -\Delta h_0=\frac{a^2}{4-k_0}\ge \tfrac14 a^2h_0 .
\]
For the form bound, test with $\eta^2/h_0$. The test is admissible by local approximation. This yields
\begin{align}
 \tfrac14\int a^2\eta^2\dvol
 &\le \int\left(2\eta\ip{\nabla\log h_0}{\nabla\eta}
                        -\eta^2|\nabla\log h_0|^2\right)\dvol\notag\\
 &=\int|\nabla\eta|^2\dvol-
                     \int|\nabla\eta-\eta\nabla\log h_0|^2\dvol .\label{eq:formexact}
\end{align}
Dropping the last square proves \eqref{eq:form}.
\end{proof}

The bound $4$ in Lemma~\ref{lem:gauge} is sufficient for this construction. The following estimate applies to any bounded positive supersolution with a positive lower bound.

\begin{lemma}\label{lem:weighted}
Suppose $1\le h_0\le H_0$ on $B_{2R}(o)$ and $-\Delta h_0\ge a^2h_0/4$ there, with the regularity of Lemma~\ref{lem:gauge}. If $v$ is nonnegative, locally Lipschitz and satisfies $\Delta v\ge-a^2v/4$ weakly, then
\begin{equation}\label{eq:weighted}
          \sup_{B_R(o)}v
              \le C(n,H_0)\left(\Avg_{B_{3R/2}(o)} v^2\right)^{1/2}.
\end{equation}
\end{lemma}

\begin{proof}
Set $u=v/h_0$. Testing the inequalities for $v$ and $h_0$ with $h_0\eta$ and $v\eta$, respectively, for $\eta\ge0$ gives
\[
  \int\ip{h_0\nabla v-v\nabla h_0}{\nabla\eta}\dvol\le0.
\]
Thus
\begin{equation}\label{eq:weighteddiv}
                 \divg(h_0^2\nabla u)\ge0
\end{equation}
in the weak sense. The coefficient $h_0^2\operatorname{Id}$ has ellipticity bounds $1,H_0^2$ relative to $g$. Extend $u$ constantly in time on $(-(3R/2)^2,0)\times B_{3R/2}(o)$. It is a nonnegative subsolution of the parabolic divergence equation with this coefficient, Riemannian measure and zero lower order terms. Apply the mean value inequality of Saloff-Coste \cite[Theorem~5.1]{SaloffCoste} with inner radius ratio $2/3$, zero Ricci lower bound and exponent one. The time average cancels and gives
\[
             \sup_{B_R(o)}u\le C(n,H_0)\Avg_{B_{3R/2}(o)}u.
\]
Since $v\le H_0u$ and $u\le v$, Cauchy--Schwarz proves \eqref{eq:weighted}.
\end{proof}

Estimates \eqref{eq:form} and \eqref{eq:weighted} can be used together even when the scalar bound for the tension is smaller than the coefficient for the directional inequality.

\begin{proposition}\label{prop:abstractdir}
Assume $1\le h_0\le H_0$ and $-\Delta h_0\ge a^2h_0/4$ on $B_{2R}(o)$ as in Lemma~\ref{lem:weighted}. Suppose $f$ satisfies $|\tau|\le a|df|$ there. If a smooth field $X$ satisfies
\[
                 \Delta |df(X)|\ge-\tfrac14 a^2|df(X)|
\]
weakly on this ball, then
\begin{align}
 \Avg_{B_{3R/2}(o)}|df|^2&\le C_n A(2R)^2/R^2,\label{eq:avgB}\\
 \sup_{B_R(o)}|df(X)|
     &\le C(n,H_0)\|X\|_{L^\infty(B_{3R/2}(o))}\frac{A(2R)}{R}.\label{eq:boundX}
\end{align}
\end{proposition}

\begin{proof}
Apply \eqref{eq:cacc} with $d=a$ and a Lipschitz function $\eta$ equal to one on $B_{3R/2}(o)$, supported in $B_{7R/4}(o)$ up to its boundary and satisfying $|\nabla\eta|\le4/R$. The local form of \eqref{eq:formexact} gives
\[
       \int_{B_{3R/2}(o)} E\dvol
          \le16A(2R)^2\int|\nabla\eta|^2\dvol
          \le C_n\frac{A(2R)^2}{R^2}V(o,2R).
\]
Volume comparison proves \eqref{eq:avgB}. Now use $v=|df(X)|$ in Lemma~\ref{lem:weighted} and $v^2\le |X|^2 E$.
\end{proof}

\subsection{Vanishing Along Bounded Killing Fields}\label{sec:vanish}

In \eqref{eq:aX} the first distance controls the completed connection square, and the second controls the derivative of the force. These distances can differ even for one symmetry.

\begin{theorem}\label{thm:one}
Let $X$ be Killing and let $f$ solve \eqref{eq:mag} on $B_{2R}(o)$. Assume $P<\infty$, \eqref{eq:curvfield} and $df([X,\xi])=0$. Choose $\mathcal E_x\subseteq\mathcal H_x\subseteq\ker df_x$ with $\nabla_v(df(X))=0$ for $v\in\mathcal E_x$. Define $a_X$ by \eqref{eq:aX} with measurable distances. If a nonnegative locally bounded function $a$ on $M$ satisfies $a_X\le a$ on the ball and $\K(a)\le k_0<4$, then
\begin{equation}\label{eq:one}
       \sup_{B_R(o)}|df(X)|\le
          C(n,k_0)\|X\|_{L^\infty(B_{3R/2}(o))}\frac{A(2R)}R .
\end{equation}
For an entire solution under the same global assumptions, $df(X)=0$ whenever
\begin{equation}\label{eq:growingX}
       \liminf_{R\to\infty}\|X\|_{L^\infty(B_{3R/2}(o))}\frac{A(2R)}{R}=0 .
\end{equation}
If $df(\xi)$ is pointwise a multiple of $df(X)$, the derivative condition can be omitted and $a_X$ can be taken to be $P\dist_g(\xi,\mathcal E_x)$.
\end{theorem}

\begin{proof}
For $v\in\mathcal E_x$ we have $df(\xi)=df(\xi-v)$. Thus
\[
           |\tau|\le P\dist_g(\xi,\mathcal E_x)|df|\le a_X|df|.
\]
Proposition~\ref{prop:kato} gives the directional inequality with $a_X$, hence also with $a$. Lemma~\ref{lem:gauge} provides $H_0=4/(4-k_0)$ in Proposition~\ref{prop:abstractdir}. This proves \eqref{eq:one}. Given \eqref{eq:growingX}, take a sequence of radii along which the right hand side tends to zero. Every fixed point belongs to all sufficiently large inner balls. The last assertion follows from the corresponding case of Proposition~\ref{prop:kato}.
\end{proof}

In particular, if $[X,\xi]=0$ and no directions have yet been eliminated, the potential is computed from
\begin{equation}\label{eq:angle}
       a_X^2=P^2|\xi|^2+L^2\dist_g(\xi,\R X)^2.
\end{equation}
On $\{X\ne0\}$ the second distance squared equals $|\xi|^2-g(\xi,X)^2/|X|^2$. At a zero of $X$ it is $|\xi|^2$. The estimate is valid with precisely these values, since the proof only uses weak inequalities with locally bounded coefficients.

A Killing field of linear growth can have nonzero image under the differential of a sublinear solution. On the rotational examples of Proposition~\ref{prop:counter}, the field $Y_0$ is Killing and $[Y_0,\xi]=0$, while $df(Y_0)=if$. In the logarithmic case of Example~\ref{ex:log} even the square potential can be arbitrarily small. To see this, for any smooth nonnegative radial $d$ on $\R^n$, $n>2$, vanishing near zero, define
\begin{equation}\label{eq:newton}
       U(r)=\int_r^\infty t^{1-n}
                        \int_0^t \rho^{n-1}d(\rho)^2\,d\rho\,dt .
\end{equation}
If the integral at zero is finite, then
\[
         -\Delta U=d^2,\qquad
         0\le U(r)\le U(0)=\frac1{n-2}\int_0^\infty \rho d(\rho)^2\,d\rho .
\]
Comparison with Dirichlet potentials on exhausting balls and monotone convergence of the minimal heat kernels give $\K(d)\le U(0)$. Taking $d=q$ from \eqref{eq:qcut} with $\gamma=1$ yields $\K(|\xi|)\le C_nc^2$. Here $|Y_0|$ grows linearly and \eqref{eq:growingX} fails.

\subsection{A Liouville Theorem for the Remaining Force}\label{sec:remaining}

Suppose now that some directions are already annihilated by $df$. They can all be used in \eqref{eq:completeQ}, irrespective of the derivative of the next variational field along them. For bounded Killing fields $X_1,\ldots,X_k$ put
\begin{equation}\label{eq:flag}
        \V_0(x)=\{0\},\qquad
        \V_j(x)=\Span\{X_1(x),\ldots,X_j(x)\}.
\end{equation}
The function $x\mapsto\dist_g(\xi(x),\V_j(x))$ is Borel measurable, since it is the infimum of the continuous functions $|\xi-\sum_{i=1}^j c_iX_i|$ for rational $c_i$. The same argument applies to the span of any subfamily. Define
\begin{align}
  \widetilde a_j^2&=P^2|\xi|^2+L^2\dist_g(\xi,\V_j)^2,\label{eq:aj}\\
 \drm&=P\dist_g(\xi,\V_k).\label{eq:remainder}
\end{align}
In \eqref{eq:remainder} the distance is computed using the actual span at a point of lower rank.

\begin{theorem}\label{thm:stages}
Assume $P<\infty$ and \eqref{eq:curvfield}. Let $X_1,\ldots,X_k$ be bounded Killing fields satisfying
\begin{equation}\label{eq:flagbrackets}
          [X_j,\xi](x)\in\V_{j-1}(x)\qquad (x\in M,\ 1\le j\le k).
\end{equation}
If $\K(\widetilde a_1)<4$, then every entire sublinear solution of \eqref{eq:mag} satisfies
\begin{equation}\label{eq:stageconcl}
             df(\V_k)=0,\qquad |\tau_g(f)|\le \drm |df| .
\end{equation}
If in addition $\D_\infty(\drm)\le\eps_n$, every such solution is constant.
\end{theorem}

\begin{proof}
Let $1\le j\le k$ and suppose $df(\V_{j-1})=0$ on $M$, which is automatic for $j=1$. By \eqref{eq:flagbrackets}, $df([X_j,\xi])=0$. Apply Proposition~\ref{prop:kato} to $V=df(X_j)$ with
\[
             \mathcal E_x=0,\qquad \mathcal H_x=\V_{j-1}(x).
\]
In \eqref{eq:completeQ} the infimum over $\V_{j-1}+\R X_j$ gives the distance to $\V_j$. In \eqref{eq:completeD} the vector $\zeta$ is still $\xi$. We obtain
\[
 \Delta|df(X_j)|\ge-\tfrac14\widetilde a_j^2 |df(X_j)|,\qquad
           |\tau_g(f)|\le P|\xi||df|\le\widetilde a_j|df|.
\]
Since $\V_1\subseteq\V_j$, we have $\widetilde a_j\le\widetilde a_1=a_{X_1}$ with $a_{X_1}$ as in \eqref{eq:angle}. Theorem~\ref{thm:one} applies with $a=\widetilde a_1$. Boundedness of $X_j$ and sublinear growth give \eqref{eq:growingX}, hence $df(X_j)=0$ on $M$. This completes the induction.

For any $v\in\V_k(x)$,
\[
         |\Phi(df(\xi))|=|\Phi(df(\xi-v))|\le P|df|\,|\xi-v|.
\]
Take the infimum over $v$. The second part of \eqref{eq:stageconcl} follows, and Corollary~\ref{cor:small} proves constancy under the stated condition on $\drm$.
\end{proof}

If $[X_i,X_j]\in\V_{j-1}$ for $i<j$, then \eqref{eq:shear} also allows $\mathcal E_x=\mathcal H_x=\V_{j-1}(x)$ at step $j$. One can then replace $|\xi|$ in the first term of \eqref{eq:aj} by $\dist_g(\xi,\V_{j-1})$. The proof above needs only the reduction in the second term.

\begin{corollary}\label{cor:family}
Let $X_1,\ldots,X_k$ be bounded Killing fields with $[X_j,\xi]=0$ for all $j$. Assume $P<\infty$ and \eqref{eq:curvfield}. If
\[
                 \min_{1\le j\le k}\K(a_{X_j})<4
\]
with the individual coefficients of \eqref{eq:angle}, then \eqref{eq:stageconcl} holds for every entire sublinear solution. The condition $\D_\infty(\drm)\le\eps_n$ again implies constancy.
\end{corollary}

\begin{proof}
Take a field realizing the minimum as the first field and order the others arbitrarily. The new family satisfies \eqref{eq:flagbrackets} and its first coefficient has square potential less than four. Apply Theorem~\ref{thm:stages}.
\end{proof}

The minimum is taken after computing each global potential. The proof uses growth at infinity to eliminate the first direction before estimating the next one. On a single ball the estimate \eqref{eq:introB} still uses the potential of the direction being estimated.

\begin{example}\label{ex:stages}
On $\R^4_y\times\R_s\times\R_t$ put $r=|y|$. Let $\chi$ be smooth, zero for $r\le e$, one for $r\ge e^2$ and valued in $[0,1]$. Define
\begin{equation}\label{eq:tail}
        d_0(r)=\frac{\chi(r)}{r\log r}\quad(r>e),\qquad d_0(r)=0\quad(r\le e).
\end{equation}
Let $Z$ be a nonzero smooth compactly supported divergence-free field on $\R^4$, for instance a rotation multiplied by a smooth radial function of compact support away from zero. With positive parameters $\delta,\eps$ take
\begin{equation}\label{eq:examplefield}
      \xi=\delta d_0(r)\big((2+\sin t)\partial_s+\partial_t\big)+\eps Z(y).
\end{equation}
The coefficient of $\partial_s$ is independent of $s$ and that of $\partial_t$ is independent of $t$, so the divergence vanishes. For $X_1=\partial_s$ and $X_2=\partial_t$ the brackets are
\[
          [X_1,\xi]=0,\qquad [X_2,\xi]=\delta d_0(r)\cos t\,X_1,\qquad
          [X_1,X_2]=0 .
\]
Thus the second field preserves the equation on maps independent of $s$.

Consider $P=1$ and $L=0$. We have $|\xi|^2\le10\delta^2 d_0^2+\eps^2|Z|^2$. For the first term use \eqref{eq:newton} in dimension four and factor the heat kernel, noting that $\int_e^\infty rd_0(r)^2\,dr\le\int_e^\infty (r\log^2 r)^{-1}\,dr=1$. The heat average of $|Z|^2$ is bounded by $\min\{\|Z\|_\infty^2,(4\pi t')^{-2}\|Z\|_2^2\}$ at time $t'$. Hence
\begin{equation}\label{eq:smalltail}
                \K(|\xi|)\le C(\delta^2+\eps^2).
\end{equation}
Here and below constants in this example may depend on $\chi,Z$. At the origin the annulus $\sqrt{t'}\le |y|\le2\sqrt{t'}$ has a fixed positive four-dimensional heat mass. For large $t'$ it gives
\[
          \big(P_{t'}|\xi|^2(0)\big)^{1/2}
                          \ge \frac{c\delta}{\sqrt{t'}\log t'} .
\]
Thus $\D_\infty(|\xi|)=\infty$. Even after removing $X_1$ the $\partial_t$ coefficient gives the same divergence. After both eliminations the remaining coefficient is $\eps|Z|$, with $\D_\infty(\eps|Z|)\le C\eps$ by Proposition~\ref{prop:lorentz}. Choose $\delta,\eps$ positive and sufficiently small. Theorem~\ref{thm:stages} gives constancy for every sublinear solution.
\end{example}

One obtains an example with a single preserving field on $\R^4\times\R_s$ by taking $\xi=\delta d_0(r)\partial_s+\eps Z(y)$. The same bounds give $\K(|\xi|)<4$, $\D_\infty(|\xi|)=\infty$ and $\D_\infty(\drm)\le\eps_5$ for sufficiently small parameters. In both examples the remaining component is nonzero on an open set.

\subsection{Invariant Coefficients and Variable Target Fields}\label{sec:variable}

The collinear case of Theorem~\ref{thm:one} requires no curvature bound on the derivative of the two-form. Here preservation of the equation has a simple scalar formulation.

\begin{corollary}\label{cor:invariant}
Let $X$ be a bounded Killing field, $b$ a smooth real function with $Xb=0$, and $\xi=bX$. Suppose that $P<\infty$ and $\K(P|bX|)<4$. Then every sublinear solution of \eqref{eq:mag} is constant for any smooth closed two-form with this operator bound.
\end{corollary}

\begin{proof}
The Killing equation implies $\divg X=0$, so $\divg(bX)=Xb=0$ and $[X,bX]=(Xb)X=0$. Since $df(\xi)=b\,df(X)$, the last assertion of Theorem~\ref{thm:one} gives $df(X)=0$. It follows that $\tau_g(f)=0$. Corollary~\ref{cor:small} with $d=0$ proves constancy.
\end{proof}

The same cancellation holds when $\xi\in\mathcal H_x+\R X$ pointwise in Theorem~\ref{thm:one}. Since $df(\mathcal H_x)=0$, $df(\xi)$ is a multiple of $df(X)$, including at zeros of $X$. No derivative bound is required for this last step.

For targets with $\Sec_N\le-\kappa<0$, a sufficient value in \eqref{eq:curvfield} is
\[
            L=\kappa^{-1/2}\sup_{q\in N,\ |u|=1}\|\nabla^N_u\Phi\|_{\op}.
\]
On a surface we can determine the precise pointwise requirement.

\begin{proposition}\label{prop:surface}
Let $N$ be an oriented Hadamard surface of Gaussian curvature $K_N$ and let $F=q\,d\mathrm{vol}_N$. Then $P=\|q\|_\infty$ and \eqref{eq:curvfield} is equivalent to
\begin{equation}\label{eq:surface}
                   |\nabla^Nq|\le L\sqrt{-K_N}.
\end{equation}
In particular, on the hyperbolic plane of curvature $-1$, every bounded smooth $q$ with bounded gradient satisfies the condition.
\end{proposition}

\begin{proof}
Rotation $J$ by $\pi/2$ in the positive direction is parallel, and $\Phi=qJ$. For $v=\pm Ju$ with $|u|=1$,
\[
            \abs{\ip{(\nabla^N_u\Phi)v}{u}}=|dq(u)|.
\]
Taking the supremum over $u$ at each point gives \eqref{eq:surface}. The form is closed since the target has dimension two.
\end{proof}

The directional dependence in \eqref{eq:angle} permits the derivative of the target field to be large when the transverse component of the source field is small. We give an example where the condition involving $L|\xi|$ would fail.

\begin{example}\label{ex:variable}
On the upper half-plane with metric $v^{-2}(du^2+dv^2)$ let $q(u,v)=\sin(\lambda\log v)$ for $\lambda>0$. Then $P=1$ and $|\nabla^N q|=\lambda|\cos(\lambda\log v)|$, so the least $L$ is $\lambda$. On $\R^4_y\times\R_s\times\R_t$ take
\[
       X=\partial_s,\qquad X'=\partial_t,\qquad
                      \xi=\delta d_0(r)\partial_s+\eps Z(y)
\]
with $d_0,Z$ from Example~\ref{ex:stages}. Both fields preserve $\xi$. By \eqref{eq:angle},
\[
       a_X^2=\delta^2d_0^2+(1+\lambda^2)\eps^2|Z|^2,\qquad
                         a_{X'}^2=(1+\lambda^2)|\xi|^2 .
\]
First fix $\delta>0$ with $\delta^2\K(d_0)<1$. Since $\K(d_0)>0$, for all sufficiently large $\lambda$ we have
\[
           \K(a_{X'})
                           \ge (1+\lambda^2)\delta^2\K(d_0)>4 .
\]
For each such $\lambda$, choose $\eps>0$ with $(1+\lambda^2)\eps^2\K(|Z|)<1$ and $\eps\D_\infty(|Z|)\le\eps_6$. Thus $\K(a_X)<2$ while $\K(a_{X'})>4$. Corollary~\ref{cor:family} eliminates both directions, and the remaining coefficient $\eps|Z|$ gives constancy. This example separates the minimum condition from a simultaneous bound on all the potentials.
\end{example}

\begin{proof}[Proof of Theorem~\ref{thm:B}]
Theorem~\ref{thm:one} with $\mathcal E_x=\mathcal H_x=0$ gives \textup{(i)}. Theorem~\ref{thm:stages} and Corollary~\ref{cor:family} give \textup{(ii)}. The collinear case of Theorem~\ref{thm:one} and Corollary~\ref{cor:invariant} give \textup{(iii)}.
\end{proof}

\section{Equal-Length Fields and Sharp Decay Conditions}\label{sec:equal}

We fix the length of the source field and vary its direction between translation and simultaneous rotation. After eliminating the translation variable, we classify the sublinear solutions on the flat model. For Hadamard targets we compare the spherical standard deviation with a first radial mode. The equality case and the improvement under uniform negative curvature describe the role of the target. We then compute how the asymptotic geometry of the source changes the radial mode itself.

\subsection{A Family of Translational and Rotational Fields}\label{sec:product}

Let $P_\varphi^4$ be $\R^4$ with a rotationally symmetric metric about its origin $o_P$. We consider
\begin{equation}\label{eq:warped}
 \begin{aligned}
       M&=P_\varphi^4\times\R_s,\qquad
       g=dr^2+\varphi(r)^2g_{\sph}+ds^2,\\
       \varphi(r)&=r\ \text{near }0,\qquad \varphi''\le0,\qquad
       \lim_{r\to\infty}\frac{\varphi(r)}r=\alpha\in(0,1].
 \end{aligned}
\end{equation}
Here $\varphi$ is smooth and $g_{\sph}$ is the unit round metric. Since $\varphi'$ is nonincreasing, the convergence of its averages on $[0,r]$ implies $\varphi'(r)\to\alpha$. Thus
\begin{equation}\label{eq:warpineq}
  \alpha\le\varphi'\le1,\qquad
  \alpha r\le\varphi(r)\le r,\qquad
  \frac{\varphi'}{\varphi}\le\frac1r .
\end{equation}
For the last inequality use $\varphi(r)=\int_0^r\varphi'(t)\,dt\ge r\varphi'(r)$. In particular $\alpha=1$ implies $\varphi=r$ on the entire half-line.

The metric is smooth at the pole and complete. For sphere fields $U,V$ independent of $r$, the connection is given by
\[
  \nabla_U\partial_r=\nabla_{\partial_r}U=\frac{\varphi'}{\varphi}U,\qquad
  \nabla_U V=\nabla^{\sph}_U V-\varphi\varphi' g_{\sph}(U,V)\partial_r .
\]
Inserting these expressions in \eqref{eq:sign} yields radial and tangential sectional curvatures $-\varphi''/\varphi$ and $(1-(\varphi')^2)/\varphi^2$, respectively. Both are nonnegative. The line factor is parallel, so $\Ric_M\ge0$. For each $\alpha\in(0,1)$ examples are obtained by taking $\varphi'(r)=1-(1-\alpha)\eta(r)$, where $\eta$ increases smoothly from zero to one between two positive radii, with $\varphi(0)=0$.

On $\sph\subset\C^2$ let $Y(\omega)=i\omega$. Its flow is $\omega\mapsto e^{it}\omega$. Extend $Y$ to $M$ keeping the polar coordinates $r,s$ fixed under this flow. It is Killing and $|Y|_g=\varphi(r)$. Fix a nonnegative smooth function $a_0$, zero near the pole, satisfying
\begin{equation}\label{eq:a0}
           \sup_{r>0}ra_0(r)\le1,\qquad
                          \int_0^\infty ra_0(r)^2\,dr<\infty .
\end{equation}
For a smooth function $\theta:(0,\infty)\to\R$ put
\begin{equation}\label{eq:family}
 \begin{aligned}
       \xi_\theta&=a_0(r)\cos\theta(r)\,\partial_s+
                                      \frac{b(r)}{\varphi(r)}Y,\\
       b(r)&=a_0(r)\sin\theta(r),\qquad I(r)=\int_0^r b(\rho)\,d\rho .
 \end{aligned}
\end{equation}
Extension by zero near $o_P$ is smooth. The two coefficients are constant on the orbits of both Killing fields. Orthogonality then gives
\begin{equation}\label{eq:equal}
       \divg\xi_\theta=0,\qquad [\partial_s,\xi_\theta]=0,\qquad
                            |\xi_\theta|=a_0(r).
\end{equation}
All balls for the growth condition can be centered at $(o_P,0)$.

We first verify the square potential bound including the part of the profile on compact intervals.

\begin{lemma}\label{lem:radpotential}
On \eqref{eq:warped}, a profile satisfying \eqref{eq:a0} obeys
\begin{equation}\label{eq:radpotential}
       \K(a_0)\le
       \int_0^\infty\frac1{\varphi(t)^3}
             \int_0^t\varphi(\rho)^3 a_0(\rho)^2\,d\rho\,dt
           \le\frac1{2\alpha}\int_0^\infty \rho a_0(\rho)^2\,d\rho .
\end{equation}
\end{lemma}

\begin{proof}
For $\rho>0$, \eqref{eq:warpineq} gives
\[
             \int_\rho^\infty\varphi(t)^{-3}\,dt
              \le\frac1\alpha\int_\rho^\infty
                       \varphi'(t)\varphi(t)^{-3}\,dt
              =\frac1{2\alpha\varphi(\rho)^2}.
\]
Exchange the order of integration in \eqref{eq:radpotential} and use $\varphi(\rho)\le\rho$. This proves finiteness and the second inequality. Let $U(r)$ denote the middle integral with outer lower endpoint $r$. Then $U$ is nonnegative, constant near zero and nonincreasing. Differentiation gives
\[
             -\Delta_M U=-\varphi^{-3}(\varphi^3 U')'=a_0^2 .
\]
On any relatively compact smooth domain of the product the Dirichlet potential of $a_0^2$ is at most $U$ by the maximum principle. Exhaustion and monotone convergence as in Lemma~\ref{lem:gauge} give $U_{a_0}\le U\le U(0)$.
\end{proof}

The potential estimate is one way to eliminate the line factor. A bounded positive solution of a radial equation gives a second criterion which permits arbitrarily large finite values of the integral in \eqref{eq:a0}.

\begin{proposition}\label{prop:remove}
Assume \eqref{eq:curvfield}, $P^2+L^2\le1$ and \eqref{eq:a0}. Suppose also that
\begin{equation}\label{eq:smallprofile}
      \frac1{2\alpha}\int_0^\infty ra_0(r)^2\,dr<4
                 \qquad\text{or}\qquad
      \sup_{r>0}\varphi(r)a_0(r)\le2\alpha .
\end{equation}
Then every sublinear entire magnetic map for \eqref{eq:family} is independent of $s$ and satisfies
\begin{equation}\label{eq:reduced}
             \tau_{P_\varphi}(f)=\frac{b(r)}{\varphi(r)}\Phi(df(Y)).
\end{equation}
Conversely, any smooth solution on $P_\varphi$ of \eqref{eq:reduced} extends by independence of $s$ to a solution of \eqref{eq:mag} with the same image growth on centered balls.
\end{proposition}

\begin{proof}
Take $X=\partial_s$. Since $[X,\xi_\theta]=0$ and $|\xi_\theta|=a_0$, the coefficient of \eqref{eq:angle} satisfies $a_X^2\le(P^2+L^2)a_0^2\le a_0^2$. Under the first bound in \eqref{eq:smallprofile}, Lemma~\ref{lem:radpotential} gives $\K(a_X)<4$, so Theorem~\ref{thm:B}\textup{(i)} and \eqref{eq:sub} imply $df(X)=0$.

Assume now the second bound in \eqref{eq:smallprofile}. Starting where $a_0$ still vanishes, solve
\begin{equation}\label{eq:hardygauge}
       \varphi H'=H^2-2\varphi'H+\tfrac14(\varphi a_0)^2,
                        \qquad H=0\ \text{near }0 .
\end{equation}
At $H=0$ the right hand side is nonnegative. At $H=\alpha$ it is at most $\alpha^2-2\alpha^2+\alpha^2=0$ by \eqref{eq:warpineq}. Scalar comparison traps the solution in $[0,\alpha]$, so it extends to every positive radius. Using $H^2-2\varphi'H\le-\alpha H$ and integrating, we obtain
\[
 H'+\frac{\alpha H}{\varphi}\le\frac14\varphi a_0^2,\qquad
 \int_0^\infty \frac{H}{\varphi}\,dr
   \le\frac1{4\alpha}\int_0^\infty\varphi a_0^2\,dr<\infty .
\]
Consequently $h_1(r)=\exp(-\int_0^r H/\varphi)$ is bounded above by one and bounded away from zero. Differentiation gives
\[
 \frac{\Delta_M h_1}{h_1}
  =\frac{H^2-\varphi H'-2\varphi'H}{\varphi^2}
  =-\frac{a_0^2}{4}.
\]
The function is constant near the pole. With $h_0=h_1/\inf h_1$, the hypotheses of Proposition~\ref{prop:abstractdir} hold for $a=a_0$. Indeed, $|\tau|\le a_0|df|$ and Proposition~\ref{prop:kato} gives $\Delta|df(X)|\ge-a_0^2|df(X)|/4$. By \eqref{eq:boundX} and sublinear growth we again obtain $df(X)=0$.

For maps independent of $s$ the term $\nabla_{\partial_s}df(\partial_s)$ vanishes and the tension on the product agrees with that on the first factor. This gives \eqref{eq:reduced} in both directions. The projection of $B_R((o_P,0))$ onto the first factor is exactly $B_R(o_P)$, which gives the last statement.
\end{proof}

For $\alpha\ge1/2$ the second condition of \eqref{eq:smallprofile} follows from $\varphi a_0\le ra_0\le1$. For example, take $ra_0(r)$ equal to one on an arbitrarily long interval of $\log r$ and cut it off smoothly to zero outside a slightly larger interval. The first quantity in \eqref{eq:smallprofile} can then be arbitrarily large.

The scale bound and integral in \eqref{eq:a0} also allow profiles with $\limsup_{r\to\infty}ra_0(r)=1$. In the variable $t=\log r$, take $e^ta_0(e^t)$ to be a sum of disjoint smooth nonnegative bumps of height one, centered at the positive integers $j$ with support lengths $\eps 2^{-j}$, where $0<\eps<1$. The integral in \eqref{eq:a0} is the squared $L^2(dt)$ norm of this sum and is at most $\eps$.

\subsection{Angular Modes and the Signed Integral Criterion}\label{sec:modes}

Suppose first that $\varphi(r)=r$, $N=\C$ and $\Phi=i$. By Proposition~\ref{prop:remove}, all sublinear maps satisfy
\begin{equation}\label{eq:flat}
       f_{rr}+\frac3r f_r+\frac1{r^2}\Delta_{\sph}f
                               =\frac{ib(r)}r Yf.
\end{equation}
We use the probability measure $d\sigma$ of the unit round sphere. A spherical harmonic of degree $\ell$ and weight $j$ satisfies
\begin{equation}\label{eq:weights}
        -\Delta_{\sph}\psi=\ell(\ell+2)\psi,\qquad Y\psi=ij\psi .
\end{equation}
The weights determine both the radial equations and the angular estimate for maps into curved targets.

\begin{lemma}\label{lem:weights}
The joint eigenspaces in \eqref{eq:weights} give an orthogonal decomposition of $L^2(\sph,\C)$. Their possible weights are $-\ell,-\ell+2,\ldots,\ell$. The degree-one spaces for $j=1$ and $j=-1$ are spanned by the two coordinate functions and by their conjugates, respectively. If $U$ is a smooth function on $\sph$ with values in a Euclidean space and mean zero, then
\begin{align}
 \int_{\sph}|dU|^2\,d\sigma&\ge3\int_{\sph}|U|^2\,d\sigma,\label{eq:roundgap}\\
 \int_{\sph}\big(|dU|^2-|dU(Y)|^2\big)\,d\sigma
                      &\ge2\int_{\sph}|U|^2\,d\sigma.\label{eq:horigap}
\end{align}
Equality in either inequality requires that all components of $U$ be first harmonics.
\end{lemma}

\begin{proof}
In polar coordinates the restrictions of harmonic homogeneous polynomials of degree $\ell$ satisfy the first equation of \eqref{eq:weights}. For completeness, on polynomials of a fixed degree use the inner product in which the real monomials $x^\nu$ are orthogonal with squared norms $\nu!$. Multiplication by $|x|^2$ is adjoint to the Euclidean Laplacian between consecutive degrees differing by two. Thus each homogeneous polynomial is a harmonic polynomial plus $|x|^2$ times a polynomial of degree two less. Iteration and density of polynomials on the sphere give completeness.

Writing a polynomial in $z,\bar z$ separates it into bidegrees $(p,q)$, $p+q=\ell$. The Laplacian lowers both degrees by one, so each bidegree of a harmonic polynomial is harmonic. Simultaneous rotation acts by $e^{i(p-q)t}$ on that summand. The monomials $z_1^p\bar z_2^q$ show that all listed weights occur. Distinct degrees are orthogonal by self-adjointness of the spherical Laplacian, and distinct weights are orthogonal by invariance of $d\sigma$ under rotation.

For a scalar mean-zero function write $U_{\ell j}$ for its orthogonal projections. Parseval's identity and integration by parts express the first integral in \eqref{eq:roundgap} as $\sum_{\ell\ge1,j}\ell(\ell+2)\|U_{\ell j}\|_2^2$. The corresponding multiplier for \eqref{eq:horigap} is
\[
                      \ell(\ell+2)-j^2\ge2\ell .
\]
Both minima occur only at $\ell=1$. Summing over components proves the result. In the notation of the subelliptic heat expansion of Baudoin and Wang \cite[Proposition~3.1]{BaudoinWang}, the horizontal eigenvalue is $4m(m+|j|+1)+2|j|$ on $\sph$, which agrees with the multiplier above for $\ell=2m+|j|$.
\end{proof}

Fix a normalized $\psi$ in \eqref{eq:weights} and put $F_\psi(r)=\int_{\sph}f(r,\omega)\overline{\psi(\omega)}\,d\sigma$. Smoothness away from $r=0$ permits differentiation under the integral. Since $Y$ is skew-adjoint on the sphere, \eqref{eq:flat} gives
\begin{equation}\label{eq:modeode}
    F_\psi''+\frac3rF_\psi'
             -\frac{\ell(\ell+2)}{r^2}F_\psi+\frac{jb(r)}rF_\psi=0 .
\end{equation}
In particular, a positive $b$ reduces the angular coefficient of the positive weight.

\begin{proposition}\label{prop:modeasym}
For a smooth solution of \eqref{eq:flat} that is regular at zero, the degree-zero coefficient is constant. Each coefficient of degree $\ell\ge1$ is of the form $c_\psi r^\ell u_{\ell j}(r)$, where $u_{\ell j}$ is positive, equals one near zero and satisfies
\begin{equation}\label{eq:modeasym}
       u_{\ell j}(r)=(C_{\ell j}+o(1))
                        \exp\left(-\frac{j I(r)}{2\ell+2}\right),
                        \qquad C_{\ell j}>0 .
\end{equation}
The constant $C_{\ell j}$ depends only on the profile and the two indices.
\end{proposition}

\begin{proof}
Near zero $b=0$, so the local solutions of \eqref{eq:modeode} are linear combinations of $r^\ell$ and $r^{-\ell-2}$. Boundedness excludes the latter. For $\ell=0$ the weight is zero and the coefficient stays constant. For positive degree put $F_\psi=c_\psi r^\ell u_{\ell j}$, using uniqueness to discard coefficients that vanish on a neighborhood of zero. The normalized factor solves
\begin{equation}\label{eq:umode}
     u_{\ell j}''+\frac{2\ell+3}r u_{\ell j}'+\frac{jb(r)}r u_{\ell j}=0.
\end{equation}
This is \eqref{eq:radode} with $m=2\ell+2$, $q=jb$. By \eqref{eq:a0},
\[
   |rjb|\le\ell< m/2-1/4,\qquad
          \int_0^\infty r j^2b(r)^2\,dr\le j^2\int_0^\infty r a_0(r)^2\,dr<\infty .
\]
Lemma~\ref{lem:riccati} proves the assertion. The complex scalar $c_\psi$ carries the phase, since the normalized radial equation is real.
\end{proof}

In degree one write $u_\pm=u_{1,\pm1}$. Equivalently,
\begin{equation}\label{eq:firstprofiles}
         u_\pm''+\frac5r u_\pm'\pm\frac{b(r)}r u_\pm=0,\qquad
                                        u_\pm=1\ \text{near }0 .
\end{equation}
For a nonzero complex linear form $A$ on $\C^2$, the maps $u_+(r)A(y)$ and $u_-(r)A(\bar y)$ are entire solutions of \eqref{eq:flat}. We show that they account for every possible nonconstant sublinear component.

\begin{theorem}\label{thm:flatclassification}
Under \eqref{eq:a0} on the Euclidean product, with $N=\C$ and $\Phi=i$, the quotient of the complex vector space of sublinear solutions by the constants is zero unless $I(r)$ tends to one of the two infinite endpoints. For $I(r)\to+\infty$ the quotient is represented by $u_+(r)A(y)$, and for $I(r)\to-\infty$ it is represented by $u_-(r)A(\bar y)$. Each nonzero quotient has complex dimension two.
\end{theorem}

\begin{proof}
Proposition~\ref{prop:remove} justifies the reduction to \eqref{eq:flat} for every sublinear solution. Fix the target base point zero. On each sphere, Cauchy--Schwarz gives
\begin{equation}\label{eq:coefficientbound}
         |F_\psi(r)|\le\|f(r,\cdot)\|_{L^2(d\sigma)}
                    \le\sup_{\omega\in\sph}|f(r,\omega)|\le A(2r)=o(r).
\end{equation}
For $r\ge2$,
\[
       |I(r)|\le |I(1)|+
                   \left(\int_1^\infty \rho b(\rho)^2\,d\rho\right)^{1/2}
                   \sqrt{\log r}.
\]
For any fixed $\ell\ge2$ and any allowed $j$, \eqref{eq:modeasym} thus implies
\[
    \log\big(r^{\ell-1}u_{\ell j}(r)\big)
                    =(\ell-1)\log r+O_{\ell,j,b}(\sqrt{\log r})\to+\infty .
\]
Consequently \eqref{eq:coefficientbound} forces each coefficient of degree at least two to vanish. This is a separate argument for every projection, with no uniformity in $\ell$ required. Completeness in Lemma~\ref{lem:weights} and continuity on each sphere now imply a pointwise identity
\[
        f(y)=c+u_+(r)A_+(y)+u_-(r)A_-(\bar y)
\]
for complex linear forms $A_\pm$. A nonzero coefficient of positive weight requires $u_+(r)\to0$, which by \eqref{eq:modeasym} is equivalent to $I(r)\to+\infty$. The negative weight requires $I(r)\to-\infty$. These two possibilities are mutually exclusive.

Conversely the indicated first harmonics extend smoothly across zero because the factors are one there. If $u_\pm\to0$, splitting $\sup_{r\le R} r u_\pm(r)$ at a fixed radius as in Proposition~\ref{prop:counter} gives $o(R)$. The extension to the product has the same growth by Proposition~\ref{prop:remove}.
\end{proof}

\begin{example}\label{ex:angles}
Let $a_0=\delta d_0$ with $d_0$ from \eqref{eq:tail}. For $0<\delta\le1$ this satisfies \eqref{eq:a0}. With $\theta=0$, $I=0$ and Theorem~\ref{thm:flatclassification} gives only constants. If $\theta=\theta_0\in(0,\pi/2]$, then
\[
          I(r)=\delta\sin\theta_0\log\log r+O(1),\qquad
          u_+(r)\sim C(\log r)^{-\delta\sin\theta_0/4}
\]
for some $C>0$, since the error in the first formula is constant for large $r$. In the proof of Lemma~\ref{lem:riccati}, $|ru_+' /u_+|\le1/2$, so $ru_+$ is strictly increasing. Taking the supremum on the ball for any nonzero linear form gives the growth in \S\ref{sec:introexample}.

For a varying angle write $t=\log\log r$ on the tail. There $a_0(r)\,dr=\delta\,dt$. If $\theta(r)=t$, then $I(r)$ differs from $-\delta\cos t$ by a constant, while $\int_0^\infty |b|=\infty$. If instead $\theta(r)=\sqrt t$ for sufficiently large $t$, then
\[
             I(r)=C+2\delta\big(\sin\sqrt t-\sqrt t\cos\sqrt t\big).
\]
This integral has subsequences tending to opposite infinities. Both varying angles admit smooth extensions at smaller radii. Neither integral has an infinite limit, and both fields give sublinear rigidity for the complex line.

The second angle also shows why one must use the full limit in \eqref{eq:sub} here. For $f=u_+(r)z_1$ with target base point zero, monotonicity of $ru_+$ gives $A(R)/R=u_+(R)$. By \eqref{eq:modeasym} this has lower limit zero and upper limit infinity. Thus a vanishing lower limit alone would allow a nonconstant solution.
\end{example}

\subsection{Rigidity for Hadamard Targets}\label{sec:variance}

For a general Hadamard target we work with the reduced equation \eqref{eq:reduced}. In this subsection we assume only that $f$ is a smooth solution of that equation, $P<\infty$ and $P\varphi |b|\le1$. These hypotheses hold after Proposition~\ref{prop:remove}. We use the second inequality of Lemma~\ref{lem:weights} to retain the energy orthogonal to $Y$ when estimating the force.

Let $c(r)$ be the barycenter of the image of the probability measure $d\sigma$ under $f(r,\cdot)$. Define
\begin{equation}\label{eq:variance}
 \begin{aligned}
 c(r)&=\mathop{\rm argmin}_{q\in N}\int_{\sph}D(q,f(r,\omega))\,d\sigma,\\
 w(r)^2&=\int_{\sph}d_N(c(r),f(r,\omega))^2\,d\sigma,\qquad
                         W(r)=\tfrac12 w(r)^2 .
 \end{aligned}
\end{equation}
Here $W$ denotes a scalar function of $r$. For fixed $r$, compactness of the spherical image gives properness of the function being minimized. By \eqref{eq:joint} its Hessian in $q$ is bounded below by the metric. The minimum is unique and characterized by
\begin{equation}\label{eq:centre}
            \int_{\sph}\log_{c(r)} f(r,\omega)\,d\sigma=0 .
\end{equation}
The same Hessian bound and the implicit function theorem give smoothness of $c$ for $r>0$. At $r=0$ we may extend the integrand to negative radii using $f(r\omega)$ in the Euclidean coordinates near the pole. Its integral is smooth and even. It follows that $c(0)=f(o_P)$, $c'(0)=0$ and
\begin{equation}\label{eq:pole}
            W(r)=O(r^2),\qquad W'(r)=O(r)\quad(r\downarrow0).
\end{equation}
Integrating the Hessian bound from the minimum along a geodesic gives the variance inequality (cf.~\cite[Proposition~4.4]{Sturm})
\begin{equation}\label{eq:variancebound}
       w(r)^2+d_N(c(r),p)^2\le
                    \int_{\sph}d_N(f(r,\omega),p)^2\,d\sigma .
\end{equation}
In particular sublinear growth of $f$ implies $w(r)=o(r)$.

Write $d_Sf$ for the angular differential computed with the unit sphere metric and let
\begin{equation}\label{eq:sphericalenergy}
   E_S=\int_{\sph}|d_Sf|^2\,d\sigma,\qquad
   E_Y=\int_{\sph}|df(Y)|^2\,d\sigma,\qquad E_H=E_S-E_Y .
\end{equation}
All three energies in \eqref{eq:sphericalenergy} are functions of $r$. For brevity write $\PT=\PT_{c(r)f(r,\omega)}$ and
\[
           Z(r,\omega)=\log_{c(r)}f(r,\omega),\qquad
           T(r,\omega)=\PT Z(r,\omega).
\]
Thus $T=\nabla_2D(c,f)$ and $\int |T|^2\,d\sigma=w^2$.

\begin{lemma}\label{lem:angular}
For every $r>0$ one has
\begin{equation}\label{eq:twogaps}
                     E_S\ge3w^2,\qquad E_H\ge2w^2 .
\end{equation}
For $0\le d\le1$ the sharp bound
\begin{equation}\label{eq:combined}
 E_S-dw\sqrt{E_Y}\ \ge\
 (3-d)w^2+(1-d/2)(E_S-3w^2)
\end{equation}
holds. In particular, equality in $E_S-dw\sqrt{E_Y}\ge(3-d)w^2$ requires $E_S=3w^2$.
\end{lemma}

\begin{proof}
At fixed $r$ the function $Z$ has mean zero in $T_cN$. Lemma~\ref{lem:hess} gives $|d_SZ(U)|\le|d_Sf(U)|$ on each tangent vector of the unit sphere. Sum over an orthonormal frame, first on the whole tangent space and then on the plane orthogonal to $Y$. Apply \eqref{eq:roundgap} and \eqref{eq:horigap} to obtain \eqref{eq:twogaps}. In particular
\[
        2w\sqrt{E_Y}\le w^2+E_Y\le E_S-w^2 .
\]
Subtracting $d(E_S-w^2)/2$ from $E_S$ gives \eqref{eq:combined}. A first harmonic with values in a Euclidean space has $E_S=3w^2$ and $E_Y=w^2$, so equality is attained.
\end{proof}

We next differentiate the minimized variance. In the polar metric \eqref{eq:warped} the tension of a map independent of $s$ has the expression
\begin{equation}\label{eq:polartau}
          \tau_{P_\varphi}(f)=\nabla_r f_r+
                  3\frac{\varphi'}{\varphi}f_r+\frac1{\varphi^2}\tau_{\sph}(f),
\end{equation}
where $\tau_{\sph}$ is computed on the unit sphere. The term from the moving center is controlled by the joint Hessian in \eqref{eq:joint}.

\begin{proposition}\label{prop:w}
For a solution of \eqref{eq:reduced} with $d(r)=P\varphi(r)|b(r)|\le1$ one has
\begin{align}
 W''+3\frac{\varphi'}\varphi W'
    &\ge \int_{\sph}|f_r-\PT c'|^2\,d\sigma+
                 \frac{E_S-dw\sqrt{E_Y}}{\varphi^2} .\label{eq:Wineq}
\end{align}
The function $w$ is nondecreasing. Wherever $w>0$ it satisfies
\begin{equation}\label{eq:wineq}
 w''+3\frac{\varphi'}\varphi w'
     \ge \frac{3-P\varphi|b|}{\varphi^2}w+
                         \frac{(1-d/2)(E_S-3w^2)}{\varphi^2 w}.
\end{equation}
If $w$ vanishes identically, $f$ is constant.
\end{proposition}

\begin{proof}
Differentiating $W$ in \eqref{eq:variance} and using \eqref{eq:centre} yields
\begin{equation}\label{eq:Wprime}
         W'=\int_{\sph}\ip{T}{f_r}\,d\sigma
             =\int_{\sph}\ip{T}{f_r-\PT c'}\,d\sigma .
\end{equation}
For the second derivative, differentiate $D$ along the pair $(c(r),f(r,\omega))$ before integrating. The first endpoint acceleration contributes $-\ip{Z}{\nabla_r c'}$ whose integral vanishes by \eqref{eq:centre}. Therefore
\begin{align}
 W''&=\int_{\sph}\Hess D\big((c',f_r),(c',f_r)\big)\,d\sigma
                    +\int_{\sph}\ip{T}{\nabla_r f_r}\,d\sigma\notag\\
    &\ge\int_{\sph}|f_r-\PT c'|^2\,d\sigma
                    +\int_{\sph}\ip{T}{\nabla_r f_r}\,d\sigma .\label{eq:Wsecond}
\end{align}
For the angular part the first endpoint is fixed. Integration of the sphere Laplacian of $D(c(r),f(r,\cdot))$ gives
\begin{equation}\label{eq:angularparts}
    -\int_{\sph}\ip{T}{\tau_{\sph}(f)}\,d\sigma
         =\int_{\sph}\tr_{\sph}\Hess_2 D(d_Sf,d_Sf)\,d\sigma
         \ge E_S .
\end{equation}
The magnetic term is bounded below by
\begin{equation}\label{eq:forceang}
        \frac{b}{\varphi}\int_{\sph}\ip{T}{\Phi(df(Y))}\,d\sigma
                \ge-\frac{P|b|}{\varphi}w\sqrt{E_Y}.
\end{equation}
Use \eqref{eq:polartau} to substitute \eqref{eq:reduced} in \eqref{eq:Wsecond}. Equations~\eqref{eq:Wprime}, \eqref{eq:angularparts} and \eqref{eq:forceang} then give \eqref{eq:Wineq}.

Lemma~\ref{lem:angular} implies $(\varphi^3 W')'\ge0$ everywhere on $(0,\infty)$. By \eqref{eq:pole} the flux $\varphi^3W'$ tends to zero at the pole, so $W'\ge0$. This proves monotonicity without dividing by $w$ at a zero. On the positive set, \eqref{eq:Wprime} and Cauchy--Schwarz give
\[
                  |w'|^2\le\int_{\sph}|f_r-\PT c'|^2\,d\sigma .
\]
Since $W''=(w')^2+ww''$, the last inequality and \eqref{eq:combined} give \eqref{eq:wineq}.

If $w\equiv0$, the map is constant on each sphere. It is a radial curve with $df(Y)=0$. Equations~\eqref{eq:reduced} and \eqref{eq:polartau} give $\nabla_r(\varphi^3 f_r)=0$. Its norm vanishes at the pole, hence $f_r=0$.
\end{proof}

For a continuous real function $B$ vanishing near zero with $\varphi |B|\le1$, denote by $q_B$ the solution of
\begin{equation}\label{eq:comparisonode}
      q_B''+3\frac{\varphi'}{\varphi}q_B'
              =\frac{3-\varphi B}{\varphi^2}q_B,\qquad
                                     q_B(r)=r\ \text{near }0 .
\end{equation}
It is positive and increasing for $r>0$. Indeed $(\varphi^3q_B')'=\varphi(3-\varphi B)q_B$ is positive as long as $q_B>0$, which precludes a first zero of $q_B'$ or $q_B$. For $b$ as in \eqref{eq:family} and $P\le1$, this applies to $B=P|b|$, which is continuous even at a change of sign of $b$.

\begin{theorem}\label{thm:comparison}
Under the assumptions of Proposition~\ref{prop:w}, set $B=P|b|$ and suppose that $b=0$ near the pole. The quotient $w/q_B$ is nondecreasing on $(0,\infty)$. On any interval $0<r_1<r_2$ where $w>0$,
\begin{align}
 \left[\varphi^3 q_B^2\left(\frac{w}{q_B}\right)'\right]_{r_1}^{r_2}
     &\ge \int_{r_1}^{r_2}
      \frac{\varphi q_B}{w}(1-\varphi B/2)(E_S-3w^2)\,dr .\label{eq:deficit}
\end{align}
In particular, for any nonconstant solution there are $r_0>0$ and $c_f>0$ such that
\begin{equation}\label{eq:lowerq}
                     w(r)\ge c_f q_B(r)\qquad(r\ge r_0).
\end{equation}
\end{theorem}

\begin{proof}
By Proposition~\ref{prop:w}, the positivity set of $w$ is empty or an interval $(r_*,\infty)$ with $r_*\ge0$. Subtract \eqref{eq:comparisonode} multiplied by $w$ from \eqref{eq:wineq} multiplied by $q_B$ and multiply by $\varphi^3$. The left side is
\[
        \big(\varphi^3(q_Bw'-wq_B')\big)'
                        =\left(\varphi^3q_B^2(w/q_B)'\right)' .
\]
This gives \eqref{eq:deficit}. Since $w'\ge0$, $\varphi^3(q_B w'-wq_B')\ge-\varphi^3wq_B'$. The latter tends to zero as $r\downarrow r_*$, also when $r_*=0$ by \eqref{eq:pole}. The increasing expression on the left thus has nonnegative lower limit. Hence $(w/q_B)'\ge0$ on the positive set. On its complement $w/q_B=0$. For a nonconstant solution choose any $r_0$ with $w(r_0)>0$ and take $c_f=w(r_0)/q_B(r_0)$.
\end{proof}

When $\varphi=r$, writing $q_B=ru$ transforms \eqref{eq:comparisonode} into \eqref{eq:radode} with $m=4$ and coefficient $B$. Under \eqref{eq:a0}, $0\le P\le1$ and \eqref{eq:family}, Lemma~\ref{lem:riccati} gives
\begin{equation}\label{eq:Euclidcomparison}
        q_{P|b|}(r)=(C+o(1))r
                  \exp\left(-\frac P4\int_0^r |b(\rho)|\,d\rho\right),
                   \qquad C>0 .
\end{equation}

\begin{corollary}\label{cor:euclid}
Let $\alpha=1$ and assume \eqref{eq:a0}, \eqref{eq:curvfield} and $P^2+L^2\le1$. Every nonconstant solution independent of $s$ satisfies \eqref{eq:introsharp}. If $\int_0^\infty |b|<\infty$, all sublinear solutions are constant. Conversely, if $b$ has one sign and the integral diverges, at least one admissible target and field admit nonconstant sublinear solutions.
\end{corollary}

\begin{proof}
Combine \eqref{eq:lowerq} and \eqref{eq:Euclidcomparison}. A sublinear solution is independent of $s$ by Proposition~\ref{prop:remove}, and \eqref{eq:variancebound} gives $w(r)=o(r)$. When the integral is finite, the positive linear lower bound contradicts this growth unless the map is constant. For a coefficient $b$ of one sign with divergent absolute integral, $I$ tends to one of the two infinite endpoints. Theorem~\ref{thm:flatclassification} supplies a counterexample in the target class.
\end{proof}

There is an equality model for the full comparison, including its radial dependence. Let $b\ge0$ and take $N=\C$, $\Phi=iP$ with $0<P\le1$. For any nonzero complex linear form $A:\C^2\to\C$ the map
\begin{equation}\label{eq:sharpmodel}
               f(r,\omega)=q_{Pb}(r)A(\omega)
\end{equation}
has mean zero on every sphere and solves \eqref{eq:reduced}. Indeed, $\Delta_{\sph} A=-3A$ and $YA=iA$, so \eqref{eq:polartau} reduces to \eqref{eq:comparisonode}. It is smooth at the pole, and $w=\|A\|_{L^2(d\sigma)}q_{Pb}$. When $b\le0$ take the conjugate angular form and $q_{P|b|}$. Thus the coefficient $1/4$ in \eqref{eq:introsharp} cannot be decreased, as seen by choosing a positive tail with divergent integral in Example~\ref{ex:angles}.

The equality case on the whole radial interval also restricts the geometry of the image. We state it for profiles in \eqref{eq:a0}. The argument uses the pointwise equality conditions in both Hessian comparisons.

\begin{proposition}\label{prop:flatequality}
Suppose $0\le P\le1$, \eqref{eq:a0} and \eqref{eq:family} hold. Let $f$ be a nonconstant solution of \eqref{eq:reduced} with $w/q_{P|b|}$ constant on $(0,\infty)$. With $p=f(o_P)$ there exists a real linear map $A:\R^4\to T_pN$ such that
\begin{equation}\label{eq:equalflat}
                c(r)=p,\qquad f(r,\omega)=\exp_p\big(w(r)A\omega\big),
                \qquad \int_{\sph}|A\omega|^2\,d\sigma=1 .
\end{equation}
The restriction of $\exp_p$ to $\operatorname{im}A$ is an isometric totally geodesic embedding. If $P>0$ and $b$ is nonzero somewhere, then $\operatorname{rank} A\ge2$. Consequently equality for all radii is impossible in a strictly negatively curved target in this case.
\end{proposition}

\begin{proof}
By hypothesis $w=Cq_{P|b|}$ with $C>0$. The vanishing left hand side in \eqref{eq:deficit} of Theorem~\ref{thm:comparison} gives $E_S=3w^2$ for every $r$. The proof of \eqref{eq:twogaps} implies
\begin{equation}\label{eq:linearlog}
        Z(r,\omega)=A_r\omega,\qquad |d_SZ(U)|=|d_Sf(U)|
                  \quad(U\in T_\omega\sph)
\end{equation}
for a linear map $A_r:\R^4\to T_{c(r)}N$. Indeed, the integral of the trace of the nonnegative difference of the two angular metrics vanishes, and equality in \eqref{eq:roundgap} gives the first harmonics. Also $E_Y=w^2$ by \eqref{eq:linearlog} and the rotation invariance of $d\sigma$.

Fix $r$ and put $L_r=\operatorname{im}A_r$. At $Z=A_r\omega$, the differential of $\exp_c$ preserves lengths on $A_r(T_\omega\sph)$ by \eqref{eq:linearlog} and on the radial direction $Z$. The quadratic form $(\exp_c)^*h-h_c$ is nonnegative by Lemma~\ref{lem:hess}. Its null space contains the span of these directions, which is $L_r$. It follows that the differential is isometric on $L_r$ at $Z$. It is isometric on this space also at every $tZ$, $0\le t\le1$. In fact a Jacobi field with $J(0)=0$, $\nabla_tJ(0)=U\in L_r$ along this segment satisfies $|J(t)|\ge t|U|$ and $|J(1)|=|U|$. Convexity forces equality throughout. The formula for $(|J|)''$ in Lemma~\ref{lem:hess} then gives $J(t)=t\PT_{c\gamma(t)}U$.

Consequently $\exp_c$ restricts to an isometry on the solid ellipsoid $A_r(\overline B_1(0))$. The length of a straight segment is preserved and the endpoint distance cannot decrease by the contraction property of $\log_c$. Thus every such segment maps to a geodesic. On the relative interior the restriction is totally geodesic, and its second fundamental form vanishes at boundary points by continuity of the derivatives of the restriction to $L_r$. Composing with the linear spherical map in \eqref{eq:linearlog} yields
\begin{equation}\label{eq:tensionlinear}
                      \tau_{\sph}(f)=-3T .
\end{equation}

The remaining nonnegative differences in the proof of \eqref{eq:wineq} must vanish, since $w$ satisfies \eqref{eq:comparisonode}. Equality in \eqref{eq:Wprime} followed by Cauchy--Schwarz gives
\begin{equation}\label{eq:radialeq}
                    f_r-\PT c'=(w'/w)T .
\end{equation}
Equality in \eqref{eq:forceang}, using $E_Y=w^2$, gives $b\Phi(df(Y))=-P|b|T$. This identity holds also at $b=0$. These are equalities of continuous fields, since equality in the integral norm gives them almost everywhere on each sphere. Equality in \eqref{eq:Wsecond} gives equality in \eqref{eq:index} pointwise. For the joining geodesic $\gamma(t)=\exp_c(tZ)$ varied in $r$ with $\omega$ fixed, the derivative $\nabla_tJ$ of its variational Jacobi field is therefore parallel in $t$. Its value at $t=1$ is $f_r-\PT c'$. Since $T=\partial_t\gamma(1)$, the torsion-free identity and \eqref{eq:radialeq} give
\[
                      \nabla_r T=(w'/w)T,\qquad \nabla_r(T/w)=0 .
\]
Use \eqref{eq:tensionlinear}, the equality for the force and \eqref{eq:comparisonode} for $w$ in the radial equation. With $e=T/w$ we obtain
\[
                  \nabla_r\big(\varphi^3(f_r-w'e)\big)=0 .
\]
By \eqref{eq:radialeq} the norm inside this covariant derivative is $\varphi^3|c'|$ and tends to zero at the pole. Hence $c'=0$. The first equality in \eqref{eq:equalflat} follows. With $c=p$ fixed, $f_r=(w'/w)T$ implies $\partial_r Z=(w'/w)Z$ by radial differentiation of $\log_p$. This proves \eqref{eq:equalflat} including the normalization.

Finally $w$ is unbounded. To see this directly, $q=q_{P|b|}$ is increasing and $(\varphi^3q')'\ge2\varphi q$. For $r$ sufficiently large, integration over $[r/2,r]$ and \eqref{eq:warpineq} give $q'(r)\ge c/r$ with $c>0$. The ellipsoids $w(r)A(\overline B_1)$ thus exhaust $\operatorname{im} A$, proving the global flatness assertion. If the image were a line, $df(Y)$ would always be collinear with $T$ wherever $T\ne0$. Skew-adjointness would contradict $b\Phi(df(Y))=-P|b|T$ at a radius with $P|b|>0$ and a point with $T\ne0$.
\end{proof}

We next determine $\Phi$ along the flat in \eqref{eq:equalflat}. Write $J_0\omega=i\omega$ on $\R^4=\C^2$.

\begin{corollary}\label{cor:magneticflat}
Under the hypotheses of Proposition~\ref{prop:flatequality}, assume in addition that \eqref{eq:curvfield} holds, $P>0$ and $b\not\equiv0$. Then $b$ has a fixed sign $\varsigma\in\{-1,1\}$ wherever it is nonzero. Identify the flat $\exp_p(E)$ with $E=\operatorname{im}A$ by \eqref{eq:equalflat}. The operator $\Phi$ preserves its tangent spaces and restricts there to $P J_E$ for a parallel orthogonal complex structure $J_E$. Moreover,
\[
                  J_E A=\varsigma A J_0,
              \qquad \operatorname{rank}_{\R} A=\dim_{\R} E\in\{2,4\}.
\]
Conversely, if a totally geodesic Euclidean flat through $p$ and a nonzero real linear map $A$ onto its tangent space at $p$ satisfy these conditions, with $\int_{\sph}|A\omega|^2\,d\sigma(\omega)=1$ and $\varsigma b=|b|$, then for each $C>0$ the map
\[
             f(r,\omega)=\exp_p\big(Cq_{P|b|}(r)A\omega\big)
\]
solves \eqref{eq:reduced} and satisfies $w=Cq_{P|b|}$.
\end{corollary}

\begin{proof}
The flat is complete by Proposition~\ref{prop:flatequality}. By the polarization argument following \eqref{eq:cyclic}, the pullback of the closed two-form $F$ to the flat is parallel. Indeed, total geodesy gives zero ambient curvature on its tangent planes, so \eqref{eq:curvfield} applies with zero right hand side. Thus the tangential projection of $\Phi$ on tangent vectors is a constant skew-adjoint operator $B$ in Euclidean coordinates.

For any radius with $b(r)\ne0$, equality in \eqref{eq:forceang} gives $b\Phi(df(Y))=-P|b|T$, as in the proof of Proposition~\ref{prop:flatequality}. In the flat coordinates the vectors $df(Y)$ and $T$ are $w A J_0\omega$ and $w A\omega$. Projection to the flat gives
\[
             BAJ_0=-P\operatorname{sgn}(b(r)) A .
\]
Since $A\ne0$, the sign is independent of the radius. Multiplication on the right by $-J_0$ gives $BA=\varsigma P A J_0$, and hence $B^2 A=-P^2 A$. As $A$ maps onto $E$, we have $B^2=-P^2\operatorname{Id}_E$. Thus $J_E=B/P$ is an orthogonal complex structure. For every tangent vector $U$, the tangential projection already has length $|BU|=P|U|$. The bound $\|\Phi\|_{\op}\le P$ forces the normal component of $\Phi U$ to vanish. The nonzero complex vector space $E$ has real dimension at most four, proving the rank assertion.

Conversely, in the prescribed flat the angular Laplacian of $A\omega$ is $-3A\omega$, and $P J_E A J_0=-\varsigma P A$. Since the flat is totally geodesic, the radial equation is therefore \eqref{eq:comparisonode} with coefficient $P|b|$. The map is smooth since $|b|=\varsigma b$ and $q_{P|b|}=r$ near zero. Its spherical center is $p$ by \eqref{eq:centre}, and the normalization gives the claimed standard deviation.
\end{proof}

Strictly negative curvature excludes the equality maps with $P|b|\not\equiv0$. A uniform negative upper bound has a further consequence for every nonconstant solution. The comparison with the harmonic profile $q_0$ of \eqref{eq:comparisonode} holds even when the rotational coefficient has divergent absolute integral.

\begin{theorem}\label{thm:negativeprofile}
On the model \eqref{eq:warped}, let $f$ be a nonconstant smooth solution of \eqref{eq:reduced} with Hadamard target satisfying $\Sec_N\le-\lambda^2$ for some $\lambda>0$. Assume only $P<\infty$ and $P\varphi|b|\le1$ for the magnetic term. Then there exist $c_f,r_0>0$ such that
\begin{equation}\label{eq:negprofile}
                       w(r)\ge c_f q_0(r)\ge c_f r\qquad(r\ge r_0).
\end{equation}
In particular, under the hypotheses of Proposition~\ref{prop:remove} and the same curvature bound, all sublinear magnetic maps on the product are constant for every choice of $\theta$.
\end{theorem}

\begin{proof}
Set $\rho=|T|=d_N(c(r),f(r,\omega))$. At $\rho>0$ write $U^\perp$ for the part of a vector $U\in T_fN$ perpendicular to $T$. The fixed-center Hessian comparison gives
\[
 \Hess_2D(U,U)\ge |U|^2+h(\rho)|U^\perp|^2,\qquad
       h(\rho)=\lambda\rho\coth(\lambda\rho)-1 .
\]
To see this, use the index form in \eqref{eq:index} with initial endpoint fixed and decompose the variational field in a parallel frame along the segment of speed $\rho$. Its longitudinal energy is at least the squared length of the longitudinal endpoint component. For the perpendicular part the index form dominates $\int_0^1 (|J'|^2+\lambda^2\rho^2|J|^2)\,dt$ in that frame. Its minimum with endpoints $0,U^\perp$ is attained by $\sinh(\lambda\rho t)U^\perp/\sinh(\lambda\rho)$ and equals $\lambda\rho\coth(\lambda\rho)|U^\perp|^2$. At $\rho=0$ the extra term is taken to be zero.

In \eqref{eq:angularparts} retain the extra Hessian term in the direction $Y$, which has unit length for the round metric. Since $\Phi$ is skew-adjoint, $\ip{T}{\Phi(df(Y))}=\ip{T}{\Phi(df(Y)^\perp)}$ when $\rho>0$. Set $D_Y=|df(Y)^\perp|$ when $\rho>0$ and $D_Y=0$ at $\rho=0$. Completing the square where $\rho>0$ gives
\[
 \frac{h(\rho)}{\varphi^2}D_Y^2
      +\frac{b}{\varphi}\ip{T}{\Phi(df(Y))}
 \ge -\frac{P^2 b^2}{4}\frac{\rho^2}{h(\rho)}
 \ge -C_\lambda P^2 b^2(1+\rho).
\]
The last inequality follows from $h(\rho)\sim\lambda^2\rho^2/3$ at zero and $h(\rho)\sim\lambda\rho$ at infinity. The combined estimate also holds at $\rho=0$ since the magnetic term vanishes.

Integrating over the sphere, use $\int_{\sph}\rho\,d\sigma\le w$, $E_S\ge3w^2$ and the radial Cauchy--Schwarz estimate in the proof of Proposition~\ref{prop:w}. On the positive set of $w$ this gives
\begin{equation}\label{eq:negvariance}
       w\left(w''+3\frac{\varphi'}{\varphi}w'\right)
                  \ge \frac{3w^2}{\varphi^2}-C_\lambda P^2 b^2(1+w).
\end{equation}
By Proposition~\ref{prop:w}, $w$ is nondecreasing and $w(r_1)>0$ for some $r_1>0$. Its original comparison \eqref{eq:wineq} yields
\[
           (\varphi^3w')'\ge 2\varphi w \qquad(r\ge r_1).
\]
For $r\ge 2r_1$, integrate over $[r/2,r]$ and use $\alpha r\le\varphi(r)\le r$ to obtain $w'(r)\ge c/r$ with $c>0$. In particular $w(r)\to\infty$.

For $w\ge1$, divide \eqref{eq:negvariance} by $w$ and multiply by $\varphi^3$. Since $P^2b^2\varphi^2\le1$, we obtain
\[
           (\varphi^3 w')'\ge\varphi(3w-C_*),\qquad
                         C_*=2C_\lambda .
\]
Set $y=w-C_*/3$. Then $(\varphi^3 y')'\ge3\varphi y$ at all sufficiently large radii. Choose $r_0$ so large that $y(r_0)>0$ and $y'(r_0)>0$ there. Since $q_0,q_0'>0$, we can choose $c_f>0$ such that $u=y-c_fq_0$ and $u'$ are both positive at $r_0$. Equation~\eqref{eq:comparisonode} gives $(\varphi^3u')'\ge3\varphi u$. As long as $u>0$, its derivative stays positive, so $u$ cannot have a first zero. This proves \eqref{eq:negprofile} without any integral bound on $b$ for the reduced equation.

To compare with $r$, use \eqref{eq:warpineq} to compute
\[
         \big(\varphi^3(rq_0'-q_0)\big)'
              =3\varphi q_0(r-\varphi\varphi')\ge0.
\]
The flux vanishes near the pole. Thus $q_0/r$ is nondecreasing and equals one near zero. This proves the second inequality in \eqref{eq:negprofile}. On the product, Proposition~\ref{prop:remove} reduces an entire sublinear map to \eqref{eq:reduced}, and \eqref{eq:variancebound} gives $w=o(r)$. This contradicts \eqref{eq:negprofile} unless the map is constant.
\end{proof}

For example, fix $\R^4\times\R_s$, the length $\delta d_0$ and a constant angle $0<\theta_0\le\pi/2$ as in Example~\ref{ex:angles}. With the standard area form on the complex line the space of sublinear solutions modulo constants has complex dimension two. With the area form on the hyperbolic plane of curvature $-1$, Theorem~\ref{thm:negativeprofile} gives only constants. The source field is unchanged, and both target operators are parallel of norm one.

\subsection{The Effect of the Asymptotic Cone Angle}\label{sec:cone}

On a cone with link $(\sph,\alpha^2 g_{\sph})$ the first nonzero spherical eigenvalue is $3/\alpha^2$. The corresponding positive homogeneity is the root of $\beta(\beta+2)=3/\alpha^2$. The relation between polynomial growth of scalar harmonic functions and the spectrum of a unique link at infinity also occurs in the dimension estimate of Huang \cite[Theorem~1.6 in the arXiv version]{Huang} for nonnegative Ricci curvature and maximal volume growth. Here the transverse metric varies with the radius and the radial equation includes a signed magnetic term. We determine both contributions to the first mode without assuming a rate of convergence to the cone.

For $r>0$ write
\begin{equation}\label{eq:coneparams}
       \eta(r)=\frac{\varphi(r)}r,\qquad
       \beta(u)=\sqrt{1+3/u^2}-1,\qquad
       \kappa(u)=\frac1{2\sqrt{u^2+3}}\quad(u>0).
\end{equation}
By \eqref{eq:warpineq}, $\eta$ is nonincreasing with initial value $1$ and limit $\alpha$. For a real coefficient $B$ define the integral
\begin{equation}\label{eq:weightedI}
                   I_\varphi(B;r)=\int_0^r\kappa(\eta(\rho))B(\rho)\,d\rho .
\end{equation}
When $\alpha=1$ and $B=b$, this is $I(r)/4$.

\begin{theorem}\label{thm:coneprofile}
Let $\varphi$ satisfy \eqref{eq:warped}. Suppose that $B$ is continuous, zero near zero, $r|B(r)|\le1$ and $\int_0^\infty rB(r)^2\,dr<\infty$. The regular solution of \eqref{eq:comparisonode} satisfies
\begin{align}
       \lim_{r\to\infty}\frac{rq_B'(r)}{q_B(r)}
            &=\beta(\alpha),\label{eq:logder}\\
       q_B(r)&=(C_B+o(1))\exp\left(
                   \int_1^r \beta(\eta(\rho))\frac{d\rho}{\rho}
                              -I_\varphi(B;r)\right),\label{eq:profileasym}
\end{align}
where $C_B>0$. In particular, for $q_0$ associated with $B=0$,
\begin{equation}\label{eq:ratiocone}
    \frac{q_B(r)}{q_0(r)}=(C_B/C_0+o(1))\exp\big(-I_\varphi(B;r)\big).
\end{equation}
\end{theorem}

\begin{proof}
Set $t=\log r$, $u(t)=\eta(e^t)$, $z(t)=rq_B'(r)/q_B(r)$ and $D_1(t)=rB(r)/u(t)$. In this proof a dot denotes differentiation with respect to $t$. The logarithmic form of \eqref{eq:comparisonode} is
\begin{equation}\label{eq:riccone}
      \dot z=\frac3{u^2}-D_1-z^2-\left(2+3\frac{\dot u}{u}\right)z .
\end{equation}
Indeed, $\dot u/u=r\varphi'/\varphi-1$ and $\dot z=z+r^2q_B''/q_B-z^2$. Positivity of $q_B,q_B'$ gives $z>0$. The quantities $u^{-1}$, $\dot u/u$ and $D_1$ are bounded by \eqref{eq:warpineq} and $r|B|\le1$. For $z$ larger than a fixed constant the right hand side of \eqref{eq:riccone} is negative. Since $z=1$ for $t\ll0$, $z$ is bounded on the real line.

Put $\gamma(t)=\beta(u(t))$ and $v=z-\gamma$. Then $\gamma^2+2\gamma=3/u^2$ and
\begin{equation}\label{eq:lincone}
       \dot v+(z+\gamma+2)v=-D_1+G,\qquad
                     G=-3\frac{\dot u}{u}z-\dot\gamma .
\end{equation}
The functions $u$ and $\gamma$ are monotone and bounded, with $u\ge\alpha>0$. Thus $\dot u,\dot\gamma$ belong to $L^1(\R)$, so $G\in L^1(\R)$. Also
\[
        \int_{\R}D_1(t)^2\,dt
                   \le \alpha^{-2}\int_0^\infty rB(r)^2\,dr<\infty .
\]
Choose $t_0$ so negative that $v=0$ on $(-\infty,t_0]$. Multiplying \eqref{eq:lincone} by $v$ and integrating up to $T>t_0$ gives
\[
      \tfrac12 v(T)^2+2\int_{t_0}^T v^2\,dt
        \le\tfrac12\int_{t_0}^T(v^2+D_1^2)\,dt+\|v\|_\infty\|G\|_1 .
\]
It follows that $v\in L^2(\R)$. Since $D_1$ and $\dot\gamma$ are bounded, \eqref{eq:riccone} gives $\dot v\in L^\infty(\R)$. If $|v|$ stayed above a fixed positive number along a sequence tending to infinity, uniform continuity would give disjoint intervals of fixed length on which $|v|$ was bounded away from zero. This would contradict square integrability. Thus $v(t)\to0$, proving \eqref{eq:logder}. This argument uses only $D_1\in L^2\cap L^\infty$ and requires no pointwise decay of $rB(r)$.

To compute the multiplicative asymptotic, set $m(t)=1/(2+2\gamma(t))$. Then $m$ is bounded and $\dot m\in L^1(\R)$. Replace $z$ in the coefficient on the left of \eqref{eq:lincone} by $\gamma+v$ and rearrange to obtain
\begin{equation}\label{eq:integrable}
                v+mD_1=-m\dot v+mG-mv^2 .
\end{equation}
The last two terms on the right are integrable. For the first one, integration by parts gives
\[
       -\int_{t_0}^T m\dot v\,dt=-m(T)v(T)+\int_{t_0}^T\dot m v\,dt ,
\]
which has a finite limit. Hence $\int_{t_0}^T(v+mD_1)\,dt$ converges as $T\to\infty$. The conversion back to $r$ uses
\[
          m(t)D_1(t)\,dt
           =\frac{B(r)}{2u(t)\sqrt{1+3/u(t)^2}}\,dr
           =\kappa(\eta(r))B(r)\,dr .
\]
Since $z$ is the derivative of $\log q_B(e^t)$, this proves that the logarithm of the ratio in \eqref{eq:profileasym} has a finite real limit. Exponentiation yields a positive leading constant. Division by the formula with $B=0$ proves \eqref{eq:ratiocone}.
\end{proof}

The radial change in the metric in \eqref{eq:profileasym} must in general be retained inside the integral. For example, let $\varphi'$ agree with $\alpha+c/\log r$ for all sufficiently large $r$, with $0<\alpha<1$ and $c>0$. One can join this derivative smoothly and monotonically to $1$ near zero by taking a nondecreasing smooth cutoff between $1$ and the indicated tail where that tail is below $1$. Integration gives
\[
      \eta(r)=\alpha+\frac c{\log r}+O((\log r)^{-2}).
\]
Taylor expansion in \eqref{eq:profileasym} for $B=0$ gives
\begin{equation}\label{eq:slow}
              q_0(r)\sim C r^{\beta(\alpha)}
                            (\log r)^{c\beta'(\alpha)},\qquad \beta'(\alpha)<0 .
\end{equation}
Thus the limiting angle determines the logarithmic growth order, while a two-sided bound by fixed multiples of the limiting power can already fail for a scalar harmonic function.

We now compare \eqref{eq:profileasym} with the variance of the reduced map. Under \eqref{eq:a0}, $P\le1$ and \eqref{eq:family}, the coefficient $B=P|b|$ satisfies every assumption of Theorem~\ref{thm:coneprofile}. By Cauchy--Schwarz,
\begin{equation}\label{eq:littleI}
         |I_\varphi(B;r)|\le C_{\alpha,B}(1+\sqrt{\log r})\qquad (r\ge2).
\end{equation}
Since the logarithmic average of $\beta(\eta)$ tends to $\beta(\alpha)$, \eqref{eq:profileasym} gives
\begin{equation}\label{eq:order}
                \lim_{r\to\infty}\frac{\log q_B(r)}{\log r}=\beta(\alpha).
\end{equation}

\begin{corollary}\label{cor:cone}
On a model \eqref{eq:warped} satisfying \eqref{eq:a0} and \eqref{eq:family}, every nonconstant solution of \eqref{eq:reduced} with $P\le1$ satisfies
\begin{equation}\label{eq:strongcone}
             w(r)\ge c_f q_0(r)\exp\big(-P I_\varphi(|b|;r)\big)
                                      \qquad(r\ge r_0)
\end{equation}
for some $c_f>0$ and $r_0>0$. Its lower logarithmic order is at least $\beta(\alpha)$. Under \eqref{eq:smallprofile}, \eqref{eq:curvfield} and $P^2+L^2\le1$, every sublinear solution on the product is constant when $0<\alpha<1$.
\end{corollary}

\begin{proof}
Apply \eqref{eq:lowerq}, \eqref{eq:ratiocone} and \eqref{eq:order}. When $\alpha<1$ one has $\beta(\alpha)>1$. Thus for each $1<\beta_*<\beta(\alpha)$ the standard deviation satisfies $w(r)\ge r^{\beta_*}$ for all sufficiently large $r$ if the reduced map is nonconstant. Under the additional assumptions, Proposition~\ref{prop:remove} reduces every sublinear product solution to this situation. The resulting growth contradicts \eqref{eq:variancebound}.
\end{proof}

For a rotational coefficient of one sign, the first mode in \eqref{eq:sharpmodel} attains the logarithmic order in \eqref{eq:order}. There is also a signed characterization relative to $q_0$ for reduced maps. It identifies the growth scale on which the dependence on direction persists after the cone angle has excluded sublinear growth.

\begin{proposition}\label{prop:relative}
Assume \eqref{eq:warped}, \eqref{eq:a0} and \eqref{eq:family}. Let $N=\C$ and $\Phi=i$. Among solutions independent of $s$, a nonconstant solution with $A(R)=o(q_0(R))$ exists precisely when $I_\varphi(b;R)\to+\infty$ or $I_\varphi(b;R)\to-\infty$. Up to constants, all such solutions in the positive case are $q_b(r)A(\omega)$ and in the negative case are $q_{-b}(r)A(\bar\omega)$ for complex linear forms $A$. Here $q_0$ is the regular first harmonic profile on $P_\varphi^4$.
\end{proposition}

\begin{proof}
Use \eqref{eq:weights} on each sphere of the reduced equation. For $\ell\ge1$ the regular radial factor $Q_{\ell j}$, normalized to be $r^\ell$ near the pole, satisfies
\[
      (\varphi^3 Q_{\ell j}')'
              =\varphi\big(\ell(\ell+2)-j\varphi b\big)Q_{\ell j}.
\]
The coefficient in parentheses is at least $\ell(\ell+1)>0$. As for \eqref{eq:comparisonode}, this implies positivity of $Q_{\ell j}$ and $Q_{\ell j}'$ on the positive half-line. Each nonzero coefficient is a complex multiple of this regular solution. The degree-zero coefficient is constant by regularity at the pole.

For $z=rQ_{\ell j}'/Q_{\ell j}$, $t=\log r$ and $u(t)=\eta(e^t)$, the logarithmic equation is
\[
       \dot z=\frac{\ell(\ell+2)}{u^2}-\frac{jrb}u
                          -z^2-\left(2+3\frac{\dot u}u\right)z.
\]
It gives a uniform upper bound for $z$ depending on $\ell$ and $\alpha$, while positivity of $Q_{\ell j}'$ gives $z>0$. Put $\gamma_\ell=\sqrt{1+\ell(\ell+2)/u^2}-1$. Then $v=z-\gamma_\ell$ satisfies \eqref{eq:lincone} with $\gamma_\ell$ in place of $\gamma$ and $D_1=jrb/u$. The energy inequality following \eqref{eq:lincone} applies since $\dot\gamma_\ell$ is integrable and bounded and $D_1\in L^2(dt)$. Hence $v\to0$, giving
\[
         \lim_{r\to\infty}\frac{\log Q_{\ell j}(r)}{\log r}
                            =\sqrt{1+\ell(\ell+2)/\alpha^2}-1 .
\]
For $\ell\ge2$ this exceeds $\beta(\alpha)$, so $Q_{\ell j}/q_0\to\infty$. Subtract the target base point $p$ before taking each positive-degree projection. The projection is unchanged and its absolute value is bounded by the spherical supremum of $|f-p|$, hence by $A(r)$ by continuity. Thus no such mode occurs.

The two first modes are $q_b$ and $q_{-b}$. By \eqref{eq:ratiocone}, the ratio of a first mode to $q_0$ tends to zero exactly in the stated signed case. Conversely these radial functions are positive and increasing, so each indicated map has ball supremum, relative to zero, equal to its boundary supremum. Adding a constant preserves the growth condition since $q_0\to\infty$.
\end{proof}

The independence of $s$ in Proposition~\ref{prop:relative} is essential for $\alpha<1$. For a purely rotational field the function $f(y,s)=s$ solves \eqref{eq:mag} with target $\C$ and $\Phi=i$. It has linear growth, which is $o(q_0(R))$ by \eqref{eq:order}, even when $b$ has compact support. The sublinear condition eliminates this line factor by Proposition~\ref{prop:remove}.

\begin{proof}[Proof of Theorem~\ref{thm:C}]
Proposition~\ref{prop:remove} removes the line factor under either alternative in \eqref{eq:introprofile}. Theorem~\ref{thm:flatclassification} and \eqref{eq:modeasym} prove \textup{(i)}. Corollary~\ref{cor:euclid} proves \textup{(ii)}, Theorem~\ref{thm:negativeprofile} proves \textup{(iii)}, and Corollary~\ref{cor:cone} proves \textup{(iv)}. The solutions \eqref{eq:sharpmodel} attain the radial comparison. Choosing a one-sign tail with divergent absolute integral in \eqref{eq:Euclidcomparison} proves the uniform optimality of $1/4$, and \eqref{eq:order} gives equality of logarithmic orders on the curved models.
\end{proof}

\medskip
\noindent\textbf{Acknowledgements}\quad
The author thanks Professor Yuxin Dong for suggesting the sublinear Liouville problem for magnetic maps.

\medskip
\noindent\textbf{Data availability}\quad
No datasets were generated or analyzed in this study.

\vspace{2em}
\begin{flushleft}
	Xin Huang (corresponding author)\\
	School of Mathematics and Statistics\\
	Nanjing University of Information Science and Technology\\
	Nanjing 210044, P. R. China\\
	17110180003@fudan.edu.cn \\
	\medskip
	
	Hui Liu\\
	School of Mathematics and Statistics\\
	Fuzhou University\\
	Fuzhou 350108, P. R. China\\
	hliu@fzu.edu.cn
\end{flushleft}

\end{document}